\documentclass[11pt,reqno,oneside]{amsart}
\usepackage[T1]{fontenc}
\usepackage{lmodern,amssymb,mathtools,microtype}
\usepackage[a4paper,textwidth=156mm,textheight=239mm,centering,headsep=7mm]{geometry}
\usepackage[unicode,bookmarksnumbered,colorlinks=true,allcolors=blue]{hyperref}
\hypersetup{pdfauthor={Zijuan Gao, Chengxiang Zhang},
  pdftitle={Classification of minimizers for the four-dimensional Newtonian liquid drop}}
\allowdisplaybreaks[1]
\numberwithin{equation}{section}
\newtheorem{theorem}{Theorem}[section]
\newtheorem{prop}[theorem]{Proposition}
\newtheorem{lem}[theorem]{Lemma}
\newtheorem{cor}[theorem]{Corollary}
\newcommand{\R}{\mathbb R}
\newcommand{\dd}{\,\mathrm{d}}
\newcommand{\om}{\omega}
\newcommand{\en}{\varepsilon}
\newcommand{\cE}{\mathcal E}
\newcommand{\HH}{\mathcal H}
\newcommand{\EE}{\mathbb E}
\newcommand{\av}[1]{\langle #1\rangle}
\newcommand{\id}{\mathrm{Id}}
\newcommand{\diver}{\operatorname{div}}
\newcommand{\tr}{\operatorname{tr}}
\newcommand{\mass}{\mathbf M}
\newcommand{\pF}{\partial F}
\newcommand{\dif}{\mathbin{\triangle}}
\newcommand{\sg}{\Sigma}
\newcommand{\ms}{m_*}
\newcommand{\arx}[1]{\href{https://arxiv.org/abs/#1}{arXiv:#1}}
\begin{document}
\title[The four-dimensional Newtonian liquid drop]{Classification of minimizers for the four-dimensional Newtonian liquid drop}
\author{Zijuan Gao, Chengxiang Zhang}
\address[]{Laboratory of Mathematics and Complex Systems (Ministry of Education),
 School of Mathematical Sciences,
 Beijing Normal University, Beijing 100875, P. R. China}
\email{gaozijuan3012@163.com}
\address[]{Laboratory of Mathematics and Complex Systems (Ministry of Education),
 School of Mathematical Sciences,
 Beijing Normal University, Beijing 100875, P. R. China}
\email{zcx@bnu.edu.cn}
\begin{abstract}
For the Newtonian liquid drop in four dimensions we prove that
the ball is the unique minimizer up to translation whenever its
energy does not exceed that of two infinitely separated balls of
half the volume. Above this threshold there is no minimizer.
At every mass $m$ the infimum is $\min_{j\ge1}j\,e_{\rm ball}(m/j)$,
where $j$ ranges over the positive integers and $e_{\rm ball}(v)$
is the energy of a ball of volume $v$.
At the threshold, the second variation and a filling inequality
for boundary patches give incompatible bounds on the boundary
spectral gap of a nonspherical minimizer. This also yields a sharp
estimate of the interaction deficit by the perimeter excess.
For larger masses we combine a sharp product inequality with
a second moment identity for the exterior capacitary potential
and a diameter bound obtained by slicing its level sets.
\end{abstract}

\maketitle

\section{Introduction}\label{sec:intro}

For $m>0$ we consider the four-dimensional Newtonian liquid drop problem
\begin{equation}\label{eq:model}
 e(m)=\inf_{\substack{E\subset\R^4\\ |E|=m}}\cE(E),\qquad
 \cE(E)=P(E)+D(E),\qquad
 D(E)=\frac12\iint_{E\times E}\frac{\dd x\dd y}{|x-y|^2}.
\end{equation}
Here $|E|$ is Lebesgue measure, and we identify measurable sets
that agree almost everywhere. We use the De Giorgi perimeter
\[
 P(E)=\sup\left\{\int_E\diver X\dd x:
   X\in C_c^1(\R^4;\R^4),\ \|X\|_\infty\le1\right\}.
\]
If $P(E)<\infty$, the perimeter in an open set $U$ is
$P(E;U)=|D\chi_E|(U)$ \cite{AFP}. For a bounded $C^1$ domain
this equals $\HH^3(U\cap\partial E)$.

Gamow's model of the nucleus \cite{Gamow} and its application to
fission by Bohr and Wheeler \cite{BW} describe the competition
between surface tension and electrostatic repulsion. In
\eqref{eq:model} both the density and the surface tension are one,
and $|x-y|^{-2}$ is the Newtonian kernel in four dimensions.

At fixed volume the ball minimizes $P$ by isoperimetry and maximizes
$D$ by the Riesz rearrangement inequality \cite{LL}. A natural test
for loss of minimality compares one ball with two balls of half its
volume at infinite separation. We call the mass at which their
energies agree the \emph{fission mass}.

For small masses the perimeter dominates. Kn\"upfer and Muratov
\cite[Theorem~3.2]{KM}
and Julin \cite[Theorem~1.1]{Julin} proved that the ball uniquely
minimizes \eqref{eq:model} up to translation. Bonacini and Cristoferi
\cite[Theorem~2.10]{BC} showed that the masses for which the ball
minimizes form an interval with a positive, finite right endpoint.
They proved uniqueness below this endpoint.

For the Riesz kernel $|x-y|^{-s}$ in $\R^N$, $N\ge2$ and $0<s<N$,
Frank and Lieb \cite{FL} proved that
strict binding implies existence. Frank and Nam
\cite[Theorems~1 and~3]{FN} proved existence up to and including
the fission mass and, for $s\le2$, nonexistence at sufficiently
large masses.

Frank \cite[Problem~2.1]{Frank} asked for which pairs $(N,s)$ the
fission mass is the exact threshold for both global minimality of
the ball and existence of minimizers.
In dimension three, Chodosh and Ruohoniemi \cite{CR} proved
uniqueness of the ball for the Coulomb kernel at volumes up to one. Chodosh
and Gianocca \cite{CG} obtained the full Coulomb classification.
Gao and Zhang \cite{GZ} extended it to exponents near $s=1$,
and Deng and Luo \cite{DL} to all $0<s<3$.

We resolve both questions for $(N,s)=(4,2)$ and determine the
infimum for every mass.

Let $B_R$ be the ball of radius $R$ centered at the origin and
$\om=|B_1|=\pi^2/2$. The energy of a ball of volume $m$ is
\begin{equation}\label{eq:ballenergy}
 e_{\rm ball}(m)=\cE\big(B_{(m/\om)^{1/4}}\big)
 =4\om^{1/4}m^{3/4}+\tfrac23\om^{1/2}m^{3/2}.
\end{equation}
Equal fission multiplies the perimeter by $2^{1/4}$ and the limiting
interaction energy by $2^{-1/2}$. Thus
$e_{\rm ball}(m)=2e_{\rm ball}(m/2)$ has a unique positive solution.
Our main result identifies this mass as the exact threshold for
attainment.

\begin{theorem}[Classification of minimizers]\label{thm:mass}
Let
\[
 \ms=\left(\frac{2}{\pi^2}\right)^{1/3}
       \left(\frac{6\sqrt 2}{1+2^{1/4}}\right)^{4/3}.
\]
\begin{enumerate}
\item[\textup{(i)}] If $0<m\le\ms$, the ball of volume $m$ is the unique
minimizer up to translation.
\item[\textup{(ii)}] If $m>\ms$, no set of volume $m$ attains $e(m)$.
\item[\textup{(iii)}] For every $m>0$,
\begin{equation}\label{eq:energyall}
 e(m)=\min_{j=1,2,\ldots} j\,e_{\rm ball}(m/j).
\end{equation}
\end{enumerate}
\end{theorem}

For $j\ge2$ the term $j\,e_{\rm ball}(m/j)$ in \eqref{eq:energyall}
is the limiting energy of $j$ equal balls whose mutual distances tend
to infinity. In particular, at $m=\ms$ both $j=1$ and $j=2$ give
the infimum, although only the single ball attains it.

Rescaling to the volume of the unit ball gives an equivalent form
of the assertion that the ball uniquely minimizes at the fission mass.

\begin{theorem}[Sharp interaction deficit]\label{thm:main}
For every set $F\subset\R^4$ of finite perimeter with $|F|=\om$,
\begin{equation}\label{eq:sharp}
 D(B_1)-D(F)\le C_*\big(P(F)-P(B_1)\big),\qquad
 C_*=\frac{\pi^2}{12}\frac{1-2^{-1/2}}{2^{1/4}-1}.
\end{equation}
Equality holds precisely for translates of $B_1$. For $P(F)>P(B_1)$
the ratio of the interaction deficit to the perimeter excess has
supremum $C_*$, which is never attained.
\end{theorem}

At the fission mass, two equal balls moving apart form a minimizing
sequence. No choice of translations can keep both balls in a fixed
bounded region. Thus local stability of the ball alone cannot settle
uniqueness at the threshold.

We compare two bounds on the boundary spectral gap of a hypothetical
nonspherical minimizer. The second variation gives an upper bound.
For the lower bound, we fill the edge of each boundary patch and use
global minimality to relate the size of the edge to the area of the
patch. Both bounds tend to zero as the perimeter approaches that of
two equal balls, yet the ratio of the lower bound to the upper bound
stays uniformly above one.

For larger masses the difficulty is to control the diameter.
In three dimensions Chodosh and Gianocca \cite{CG} apply Gauss--Bonnet
to level surfaces of the exterior capacitary potential. In four
dimensions the regular levels are three-dimensional. We bound the
diameter from above by averaging curvature estimates for their
two-dimensional hyperplane sections, with weights adapted to a
diameter. A second moment identity for the exterior potential and
a boundary variance estimate give an incompatible lower bound.

The paper is organized as follows. Section~\ref{sec:product} proves
a sharp product inequality. Sections~\ref{sec:stab}--\ref{sec:compare}
establish the spectral bounds and prove uniqueness at the fission mass.
Section~\ref{sec:end} derives the sharp deficit inequality and treats
masses below and just above the threshold. Sections~\ref{sec:compballs}
and~\ref{sec:exterior} give the comparison with separated balls and the
exterior estimates. Sections~\ref{sec:necessary}--\ref{sec:finish}
complete the classification and determine the infimum for all masses.

\section{Normalization and a sharp product inequality}\label{sec:product}

For $|F|=\om$ we write $p=p(F)$ and $d=d(F)$, where
\[
 p(G)=\frac{P(G)}{P(B_1)},\qquad d(G)=\frac{D(G)}{D(B_1)} .
\]
Equal fission determines the constants
\[
 a=2^{1/4},\qquad k=\frac{a-1}{1-a^{-2}}=\frac{a^2}{1+a}.
\]

\begin{lem}[The two mass scales]\label{lem:scaling}
For $R>0$ and $|F|=\om$,
\begin{equation}\label{eq:scale}
 \frac{\cE(RF)}{4\om R^3}
 =\frac{R^3P(F)+R^6D(F)}{4\om R^3}=p+\frac{\om R^3}6d .
\end{equation}
The energy of $B_R$ equals the limiting energy of two balls of half
its volume at infinite separation if and only if
\begin{equation}\label{eq:constants}
 \frac{\om R^3}6=k,\qquad\text{equivalently}\qquad
 \om R^4=\om^{-1/3}(6k)^{4/3}=\ms .
\end{equation}
Among balls the energy per unit volume is minimized at
$R_0=(3/\om)^{1/3}$, and $m_0=\om R_0^4$ satisfies $m_0<\ms<2m_0$.
The constants in the normalized energy satisfy
\begin{equation}\label{eq:dec}
 1.189<a<1.19,\qquad
 \tfrac{31}8<6k<\tfrac{97}{25} .
\end{equation}
\end{lem}
\begin{proof}
The Newtonian potential of $E$ is
\[
 v_E(x)=\int_E\frac{\dd y}{|x-y|^2},\qquad
 D(E)=\frac12\int_E v_E(x)\dd x .
\]
Since $-\Delta |x|^{-2}=4\pi^2\delta_0=8\om\delta_0$, the radial
potential $v=v_{B_1}$ satisfies
\[
 -r^3v'(r)=8\om\int_0^{\min(r,1)}s^3\dd s
 =2\om\min(r^4,1),\qquad v(\infty)=0 .
\]
Hence
\[
 v_{B_1}(x)=\begin{cases}
 \om(2-|x|^2),&|x|\le1,\\
 \om |x|^{-2},&|x|>1.
 \end{cases}
 \qquad
 \begin{aligned}
 P(B_1)=&\;4\om,\\
 D(B_1)=&\;2\om^2\int_0^1(2-r^2)r^3\dd r=\tfrac23\om^2 .
 \end{aligned}
\]
The scaling laws $P(RF)=R^3P(F)$ and $D(RF)=R^6D(F)$ give
\eqref{eq:ballenergy} and \eqref{eq:scale}. As the separation tends
to infinity, the normalized energy of the pair tends to
$a+(\om R^3/6)a^{-2}$. Equating this to $1+\om R^3/6$ gives
\eqref{eq:constants}. The minimizing radius follows from
\[
 \frac{\dd}{\dd R}\frac{\cE(B_R)}{|B_R|}
 =\frac{\dd}{\dd R}\left(\frac4R+\frac{2\om R^2}3\right)
 =\frac4{R^2}\left(\frac{\om R^3}3-1\right).
\]
Since $\om R_0^3/6=1/2$ and $\om(aR_0)^3/6=a^3/2$, the mass
inequalities follow from
\[
 k-\tfrac12=\frac{(a-1)(2a+1)}{2(1+a)}>0,\qquad
 \frac{a^3}2-k=\frac{a^2(a-1)(a+2)}{2(1+a)}>0.
\]
All terminating decimals denote exact rationals. Since $a^4=2$ and
$s^2/(1+s)$ increases on $(0,\infty)$, \eqref{eq:dec} follows from
\[
 (1.1891)^4<2<(1.19)^4,\qquad
 \tfrac{31}8<\frac{6(1.1891)^2}{2.1891}
 <6k<\frac{6(1.19)^2}{2.19}<\tfrac{97}{25}.\qedhere
\]
\end{proof}

We use the outer unit normal $\nu$ and the conventions
$A=\nabla_{\partial E}\nu$, $H=\tr A$ and $\dd S=\dd\HH^3$ on
$\partial E$. Thus $H=3/R$ on $\partial B_R$.

\begin{lem}[Regularity and stationarity]\label{lem:regularity}
For $\sigma>0$, every minimizer $E$ of $P+\sigma D$ at mass $m>0$
has a bounded connected open representative with $C^{3,\beta}$
boundary for every $0<\beta<1$. On this boundary,
\begin{equation}\label{eq:pressure}
 H+\sigma v_E=\lambda_E,\qquad 4m\lambda_E=3P(E)+6\sigma D(E).
\end{equation}
\end{lem}
\begin{proof}
Apply \cite[Theorem~2.7]{BC} with dimension $N=4$, exponent
$\alpha=2$ and coefficient $\sigma/2$ of the double integral.
Since $N-8<0$ and $N-\alpha-1=1$, there is no singular set, and the
bounded open representative has the stated regularity. A boundary
chart meets only one component of the open set. By compactness
the components are finite in number with disjoint closures. Their
perimeters add, so indecomposability gives connectedness.

For a compactly supported $C^2$ field $Y$, the first variation
\cite[Theorem~3.3]{BC} gives
\[
 \delta(P+\sigma D)[Y]=\int_{\partial E}(H+\sigma v_E)Y\cdot\nu\dd S,
 \qquad \delta|E|[Y]=\int_{\partial E}Y\cdot\nu\dd S .
\]
Taking $Y=x$ near $\overline E$ gives $3P(E)+6\sigma D(E)$ and
$4m\ne0$, respectively, by dilation. The multiplier rule now yields
\eqref{eq:pressure} on all components of $\partial E$.
\end{proof}

Whenever we use a minimizer as a domain, we take the open
representative of Lemma~\ref{lem:regularity}.

We give a measure formulation of the capacitary inequality of
Agostiniani and Mazzieri \cite[Theorem~1.1(ii) and Remark~1]{AM}
in dimension four. The measure will also enter the exterior
estimates in Section~\ref{sec:exterior}.

\begin{lem}[Capacitary boundary inequality]\label{lem:capacity}
Let $\Omega$ be a bounded connected $C^{3,\beta}$ domain in $\R^4$,
$0<\beta<1$. Let $U_\infty$ be the unbounded component of
$\R^4\setminus\overline\Omega$ and $K=\R^4\setminus U_\infty$.
For the capacitary potential
\[
 \Delta u=0\ \text{in }U_\infty,\qquad u=1\ \text{on }K,\qquad
 u(x)\longrightarrow0\quad(|x|\to\infty),
\]
let $g=|\nabla u|$ on $\overline{U_\infty}$, with derivatives taken
from the exterior. Then
\begin{equation}\label{eq:layer}
 \dd\mu=\frac{g}{4\pi^2}\dd S\ \text{on }\partial K,\qquad
 u(x)=\int_{\partial K}\frac{\dd\mu(y)}{|x-y|^2},\qquad
 \int_{\partial K}v_\Omega\dd\mu=|\Omega|.
\end{equation}
Write $C=\mu(\partial K)$. The distribution $\lambda=\Delta\psi/(4\pi^2)$,
where $\psi=g/\sqrt u$, is a nonnegative Radon measure on $U_\infty$, and
\begin{equation}\label{eq:capboundary}
 \int_{\partial K}(H-\tfrac32g)\dd\mu
 =\int_{U_\infty}u\dd\lambda\ge0 .
\end{equation}
Equality holds precisely when $K$ is a closed ball.
\end{lem}
\begin{proof}
The closures of the bounded complementary components meet
$\overline\Omega$, so $K$ is connected. In a graph chart at a point of
$\partial K$, the exterior side is connected and meets $U_\infty$.
Thus $\partial K$ is relatively open and closed in $\partial\Omega$,
with the same outward normal. Boundary regularity for the Dirichlet
problem, the maximum principle and the Hopf lemma give
\[
 u\in C^{3,\beta}_{\rm loc}(\overline{U_\infty}),\quad
 0<u<1\ \text{in } U_\infty,\quad
 g=-\partial_\nu u>0\ \text{on }\partial K .
\]
Extending $u$ by one gives $-\Delta u=g\HH^3\lfloor_{\partial K}$
in distributions. For every compact embedded $C^1$ hypersurface
$S\subset\R^4$, graph charts give $\HH^3(S\cap B_s(x))\le c s^3$
uniformly in $x$ for small $s$. Dyadic summation yields
\begin{equation}\label{eq:local-kernel}
 \int_{S\cap B_s(x)}\frac{\dd S_y}{|x-y|^2}
 \le 4c\sum_{j\ge0}2^{-j}s=8cs .
\end{equation}
Taking $S=\partial K$ gives continuity of the layer potential in \eqref{eq:layer}.
The difference from $u$ is harmonic on $\R^4$ and vanishes at infinity,
so it is zero. Tonelli's theorem gives
\[
 \int_{\partial K}v_\Omega\dd\mu
 =\int_\Omega\int_{\partial K}|x-y|^{-2}\dd\mu(y)\dd x
 =\int_\Omega u\dd x=|\Omega|.
\]

For $g_\eta=(g^2+\eta^2)^{1/2}$, $\eta>0$, harmonicity gives
\[
 \tfrac12\Delta(g^2)=|D^2u|^2,\qquad
 g_\eta\nabla g_\eta=D^2u\nabla u.
\]
Consequently
\[
 g_\eta\sqrt u\,\Delta(g_\eta/\sqrt u)=
 |D^2u|^2-\frac{|D^2u\nabla u|^2}{g_\eta^2}
 -\frac{D^2u(\nabla u,\nabla u)}{u}
 +\frac{3g_\eta^2 g^2}{4u^2}.
\]
At $g=0$ the right-hand side is $|D^2u|^2$. At $g>0$ it is
nondecreasing in $\eta$ and can be evaluated at $\eta=0$.
In a frame adapted to the level $\Gamma$ with last vector
$\nu=-\nabla u/g$ and shape operator $A=\nabla_\Gamma\nu$,
\begin{equation}\label{eq:level-hessian}
 D^2u=
 \begin{pmatrix}
 -gA&-\nabla_\Gamma g\\
 -(\nabla_\Gamma g)^\top&gH
 \end{pmatrix},\qquad \partial_\nu g=-gH ,
\end{equation}
by differentiating $\nabla u=-g\nu$ and taking the trace. Hence
\begin{align*}
 g\sqrt u\,\Delta\psi
 =&\;g^2|A|^2+|\nabla_\Gamma g|^2-\frac{g^3H}{u}+\frac{3g^4}{4u^2}\\
 =&\;g^2\left(\left|A-\frac{g}{2u}\id\right|^2
                +|\nabla_\Gamma\log g|^2\right).
\end{align*}
Thus $g_\eta/\sqrt u$ is subharmonic, as is its locally uniform
limit $\psi$. This proves positivity of $\lambda$ and gives on $\{g>0\}$
\begin{equation}\label{eq:regular-density}
 4\pi^2\dd\lambda=\frac{g}{\sqrt u}
 \left(\left|A-\frac{g}{2u}\id\right|^2+
        |\nabla_\Gamma\log g|^2\right)\dd x .
\end{equation}

For a bounded $C^2$ open set $D\subset U_\infty$ with $g>0$ on
$\partial D$ and outer normal $n$, we use Green's identity
\begin{equation}\label{eq:weak-green}
 4\pi^2\int_D F\dd\lambda
 =\int_D\psi\Delta F\dd x+
 \int_{\partial D}(F\partial_n\psi-\psi\partial_n F)\dd S
\end{equation}
for $F\in C^2(\overline D)$ or $F\in C^1(\overline D)$ harmonic in $D$.
For $F\in C^2(\overline D)$, take $\chi\in C_c^\infty(D)$ equal to
one off a collar where $g>0$. Add the distributional identity for
$\chi F$ (by $C^2$ approximation) to Green's identity for $(1-\chi)F$
in the collar. For harmonic $F$, apply this result to
$D_s=\{x\in D:\operatorname{dist}(x,\partial D)>s\}$ and let $s\downarrow0$.
The parallel boundaries converge in $C^1$, and $\lambda(D)<\infty$
since $\psi$ is $C^2$ in the closed collar.

With $r=|x|$, the compact support of $\mu$
in \eqref{eq:layer} gives
\begin{equation}\label{eq:farfield}
 u=Cr^{-2}+O(r^{-3}),\quad
 g=2Cr^{-3}+O(r^{-4}),\quad
 \psi=2\sqrt C\,r^{-2}+O(r^{-3}),
\end{equation}
where each differentiation improves the decay by one power of $r$.
For $D=B_R\setminus K$ and $R$ large, the inner boundary has
$n=-\nu$. By \eqref{eq:level-hessian},
\[
 \partial_n u=g,\qquad \partial_n\psi=g(H-g/2),\qquad
 u\partial_n\psi-\psi\partial_n u=g(H-3g/2).
\]
The outer flux is $O(R^{-2})$ by \eqref{eq:farfield}.
Taking $F=u$ in \eqref{eq:weak-green} and letting $R\to\infty$
proves \eqref{eq:capboundary} by monotone convergence.

In the equality case $u>0$ gives $\lambda=0$. The nonnegative harmonic
function $\psi$ is positive near infinity, hence positive throughout
$U_\infty$. By \eqref{eq:regular-density},
\[
 A=\frac g{2u}\id,\qquad \nabla_\Gamma g=0,\qquad
 \nabla g=-gH\nu=\frac{3g}{2u}\nabla u .
\]
Connectedness and \eqref{eq:farfield} give
$g/u^{3/2}=2/\sqrt C$. For $V=C/u$, \eqref{eq:level-hessian} yields
\[
 D^2V=\frac{2C}{u^3}\nabla u\otimes\nabla u-\frac C{u^2}D^2u
     =\frac{Cg^2}{2u^3}\id=2\id,\qquad
 |\nabla V|^2=\frac{C^2g^2}{u^4}=4V .
\]
Thus $V=|x-x_0|^2$ for some $x_0$. Since $V>C$ in $U_\infty$ and
$V=C$ on $\partial K$, the exterior is open and relatively closed
in $\{|x-x_0|>\sqrt C\}$. Hence $K=\overline B_{\sqrt C}(x_0)$.
Conversely, on a sphere of radius $R$ we have $g=2/R$ and $H=3/R$.
\end{proof}

\begin{prop}[Sharp product inequality]\label{prop:prod}
For $0<|E|<\infty$ one has
\begin{equation}\label{eq:prod}
 P(E)^2D(E)\ge \frac{16\pi^2}{3}|E|^3,\qquad
 p(E)^2 d(E)\ge (|E|/\om)^3 .
\end{equation}
Equality in either form characterizes balls.
\end{prop}

\begin{proof}
Suppose first that $E$ attains $e(m)$. Apply Lemma~\ref{lem:capacity}
to the representative in Lemma~\ref{lem:regularity}. The outer normals
agree on $\partial K\subset\partial E$, so $P(K)\le P(E)$. By
\eqref{eq:pressure} with $\sigma=1$, \eqref{eq:layer},
\eqref{eq:capboundary} and Cauchy--Schwarz,
\begin{align*}
 C\lambda_E
 =&\;m+\int_{\partial K}H\dd\mu\\
 \ge&\;m+\frac{3}{8\pi^2}\int_{\partial K}g^2\dd S
 \ge m+\frac{3(4\pi^2C)^2}{8\pi^2P(K)}.
\end{align*}
Thus
\begin{equation}\label{eq:lamprod}
 \lambda_E\ge\frac mC+\frac{6\pi^2 C}{P(K)}
 \ge\frac mC+\frac{6\pi^2 C}{P(E)}
 \ge 2\sqrt{\frac{6\pi^2 m}{P(E)}} .
\end{equation}
Substituting \eqref{eq:lamprod} into \eqref{eq:pressure} gives
\begin{equation}\label{eq:unit}
 \frac{e(m)}m=\frac{P(E)}{2m}+\frac{2\lambda_E}3
 \ge\frac{P(E)}{2m}+\frac43\sqrt{\frac{6\pi^2m}{P(E)}}
 \ge\frac6{R_0}.
\end{equation}
Indeed, for $b=P(E)/(2m)$ and $h=\tfrac23\sqrt{6\pi^2m/P(E)}$,
\[
 bh^2=\frac{4\pi^2}3=\frac8{R_0^3},\qquad
 b+2h\ge3(bh^2)^{1/3}=\frac6{R_0}.
\]
Equality requires $b=h=2/R_0$, equality in \eqref{eq:capboundary}
and $P(K)=P(E)$. Thus $K$ is a ball. Any inner boundary would have
positive area, so $E$ is a ball of radius $4m/P(E)=R_0$.

To pass from minimizers to all competitors, observe that dilation
and isoperimetry give
\begin{equation}\label{eq:dilatione}
 r^{3/4}\le\frac{e(rm)}{e(m)}\le r^{3/2}\quad(r\ge1),
 \qquad \frac{e(m)}m\ge4\left(\frac{\om}{m}\right)^{1/4}.
\end{equation}
Thus $e$ is continuous on $(0,\infty)$ and $e(m)/m\to\infty$ as
$m\downarrow0$. For $M>0$ choose
$m=\min\operatorname*{arg\,min}_{0<s\le M}e(s)/s$.
By the choice of the smallest minimizing mass, for $0<s<m$,
\[
 e(s)+e(m-s)>s\,\frac{e(m)}m+(m-s)\frac{e(m)}m=e(m).
\]
The strict binding criterion \cite[Theorem~3.1 and Remark~3.7]{FL}
applies in dimension four at exponent two. Thus $e(m)$ is attained and
\eqref{eq:unit} gives $e(M)/M\ge e(m)/m\ge6/R_0$ for every $M>0$.

For every $0<|E|<\infty$,
\[
 0<v_E(x)\le\int_{B_1}|y|^{-2}\dd y+|E|=2\om+|E|,
 \qquad 0<D(E)\le\tfrac12|E|(2\om+|E|).
\]
The assertion is immediate if $P(E)=\infty$. Otherwise, applying
$e(t^4|E|)\ge 6t^4|E|/R_0$ to the competitor $tE$ gives
\[
 (6|E|/R_0)^3
 \le\min_{t>0}\big(P(E)/t+t^2D(E)\big)^3
 =\frac{27}{4}P(E)^2D(E).
\]
The optimal scale satisfies $t^3=P(E)/(2D(E))$.
Since $R_0^3=6/\pi^2$ and $P(B_1)^2D(B_1)=(16\pi^2/3)\om^3$,
this proves both forms of \eqref{eq:prod}.
Equality makes $tE$ a fixed-mass minimizer attaining equality in
\eqref{eq:unit}, hence a ball. Every ball gives equality by scaling.
\end{proof}

The product inequality restricts both the perimeter and the
interaction of any nonspherical minimizer at the fission mass.

\begin{lem}[Perimeter range at the fission mass]\label{lem:range}
The minimum of $p(F)+kd(F)$ under $|F|=\om$ is attained. If $F$
is a nonspherical minimizer, then $1<p<a$ and
\begin{equation}\label{eq:interval}
 0<\en:=p^2d-1\le e_p:=
 \frac1k(p-1)(a-p)\left(p+\frac a{1+a}\right).
\end{equation}
\end{lem}
\begin{proof}
Frank and Nam \cite[Theorem~1]{FN} give existence at mass $\ms$.
Rescaling by \eqref{eq:scale}--\eqref{eq:constants} gives the first claim.
Strict isoperimetry gives $p>1$. By Proposition~\ref{prop:prod}
and comparison with $B_1$,
\[
 0<p^2d-1
 \le p^2\left(1-\frac{p-1}{k}\right)-1
 =(p-1)(1+p-p^2/k)
 =\frac{(p-1)(a-p)}{k}\left(p+\frac a{1+a}\right).
\]
The last expression is positive only for $p<a$ in this range.
\end{proof}

\section{Stability and reflection of the normals}\label{sec:stab}

Suppose $F$ is a nonspherical minimizer of $p(F)+kd(F)$ at volume
$\om$. By Lemma~\ref{lem:range}, $1<p<a$ and $0<\en\le e_p$.
We estimate the spectral gap
\begin{equation}\label{eq:lambda}
 \lambda_F=\inf_{\substack{0\ne f\in H^1(\pF)\\ \int_{\pF} f\dd S=0}}
 \frac{\int_{\pF}|\nabla_{\pF} f|^2\dd S}{\int_{\pF} f^2\dd S}.
\end{equation}
If $\pF$ is disconnected then $\lambda_F=0$. We first relate
$\lambda_F$ to the deviation of the shape operator from the identity.

For $\Omega=pF$, $\sg=\partial\Omega$ and $Q=6k/p^3$, we use
the normalized surface measure and the corresponding averages
\[
 \dd\sigma=\frac{\dd S}{P(\Omega)},\qquad
 \av f=\int_\sg f(x)\dd\sigma(x),\qquad
 \EE h=\iint_{\sg\times\sg}h(x,y)\dd\sigma(x)\dd\sigma(y).
\]
Choose the origin so that $\av x=0$. For the shape operator $A=\nabla_\sg\nu$,
the potential $U=v_\Omega/\om$ and the kernel $K(x,y)=|x-y|^{-2}$,
let
\[
 Z=\av{|x-\nu|^2},\quad G=\av{|A-\id|^2},\quad
 \delta=\av U-1,\quad X=p^4\EE K-1 .
\]

\begin{lem}[Stability under volume-preserving variations]\label{lem:stab}
The curvature and the boundary spectral gap satisfy
\begin{equation}\label{eq:ray}
 \frac{\lambda_F}{p^2}Z\le G\le 2Q\en+4Q(X-\delta).
\end{equation}
\end{lem}
\begin{proof}
By scaling,
\begin{equation}\label{eq:scaled}
 |\Omega|=p^4\om,\qquad P(\Omega)=4p^4\om,\qquad
 D(\Omega)=p^6D(F)=p^4D(B_1)(1+\en).
\end{equation}
Thus
\[
 \av\nu=0,\qquad \av{x\cdot\nu}=\frac{4|\Omega|}{P(\Omega)}=1,\qquad
 Z=\av{|x|^2}-1 .
\]
Applying \eqref{eq:lambda} to the four components of $x-\nu$
after rescaling gives
\[
 \frac{\lambda_F}{p^2}Z
 \le\av{|\nabla_\sg(x-\nu)|^2}=\av{|\id-A|^2}=G .
\]

With $p=p(F)$ fixed, every competitor $E$ of volume $\om$ satisfies
\[
 P(pE)+(Q/\om)D(pE)=4\om p^3[p(E)+kd(E)] .
\]
Thus $\Omega$ minimizes $\mathcal J=P+(Q/\om)D$ at volume $p^4\om$.
By \eqref{eq:pressure} and \eqref{eq:scaled},
\begin{equation}\label{eq:stationary-scaled}
 H+QU=\Lambda=3+Q(1+\en),\qquad \av H=3+Q(\en-\delta).
\end{equation}
Write $h=x\cdot\nu$. Differentiating $D(t\Omega)$ and integrating
$-\Delta U=8\chi_\Omega$ give
\begin{equation}\label{eq:EL}
 \av{hU}=\frac{6D(\Omega)}{\om P(\Omega)}=1+\en,\qquad
 \av{\partial_\nu U}=-\frac{8|\Omega|}{P(\Omega)}=-2.
\end{equation}
For the flux formula one can mollify $U$, since
$\nabla |x|^{-2}\in L^1_{\rm loc}(\R^4)$ gives $U\in C^1(\R^4)$
and $\Delta U$ is locally integrable.

For $f,g\in C^2(\sg)$ the symmetric form
\begin{equation}\label{eq:L}
 L(f,g)=\av{\nabla_\sg f\cdot\nabla_\sg g+
               (Q\partial_\nu U-|A|^2)fg}
      +4Qp^4\EE[K(x,y)f(x)g(y)]
\end{equation}
is finite by \eqref{eq:local-kernel}. If $\av f=0$, extend $f\nu$
by normal projection and a cutoff to a compactly supported $C^2$
field $Y$. Let $\Omega_t$ be the image of $\Omega$ under its flow.
For $V(t)=|\Omega_t|$ and $s(t)=(V(0)/V(t))^{1/4}$,
\begin{align*}
 V'(0)=&\;\int_\sg f\dd S=0,\qquad
 V''(0)=\left.\frac{\dd}{\dd t}\int_{\Omega_t}\diver Y\dd x\right|_{t=0}
       =\int_\sg f\diver Y\dd S,\\
 s'(0)=&\;0,\qquad s''(0)=-V''(0)/(4|\Omega|).
\end{align*}
By \cite[Theorem~3.3]{BC} with double-integral coefficient $Q/(2\om)$
and zero tangential velocity, using \eqref{eq:stationary-scaled},
\[
 \left.\frac{\dd^2}{\dd t^2}\mathcal J(\Omega_t)\right|_{t=0}
 =P(\Omega)L(f,f)+\Lambda V''(0).
\]
Here $QP(\Omega)/\om=4Qp^4$ in \eqref{eq:L}. By minimality,
scaling and \eqref{eq:pressure},
\begin{align*}
 0\le&\;\left.\frac{\dd^2}{\dd t^2}\mathcal J(s(t)\Omega_t)\right|_{t=0}\\
 =&\;P(\Omega)L(f,f)+\Lambda V''(0)
   +s''(0)\big[3P(\Omega)+6(Q/\om)D(\Omega)\big]\\
 =&\;P(\Omega)L(f,f).
\end{align*}
This applies to $f=1-h$ even when $\sg$ is disconnected.

To compute $L(f,h)$, use
$\Delta_\sg x=-H\nu$, $\Delta_\sg\nu=\nabla_\sg H-|A|^2\nu$
and $\nabla_\sg x:\nabla_\sg\nu=H$. Thus
\[
 (-\Delta_\sg-|A|^2)h=-H-x^\top\cdot\nabla_\sg H .
\]
By the divergence theorem and homogeneity,
\begin{align*}
 4p^4\int_\sg K(x,y)h(y)\dd\sigma(y)
 =&\;\om^{-1}\int_\Omega(4K+y\cdot\nabla_yK)\dd y\\
 =&\;2U(x)-x\cdot\nabla U(x).
\end{align*}
The flux on a sphere of radius $r$ excised about $x$ is $O(r)$.
Integration by parts in \eqref{eq:L} and \eqref{eq:stationary-scaled} yield
\[
 L(f,h)=\av{f\big[-H+2QU-x^\top\cdot\nabla_\sg(H+QU)\big]}
       =\av{f(-\Lambda+3QU)} .
\]
By \eqref{eq:EL},
\begin{align*}
 L(1,1)=&\;-\av{|A|^2}-2Q+4Q(1+X),\\
 L(1,h)=&\;-\Lambda+3Q(1+\delta),\\
 L(h,h)=&\;-\Lambda+3Q(1+\en).
\end{align*}
Using $G=\av{|A|^2}-2\av H+3$ and \eqref{eq:stationary-scaled}, we obtain
\[
 0\le L(1-h,1-h)=-G+2Q\en+4Q(X-\delta).\qedhere
\]
\end{proof}

To estimate $X$ we compare the two normals after reflecting one
across the hyperplane perpendicular to the chord, as in the
surface comparison of Hoisington and McGrath \cite{HM}.

\begin{lem}[Reflection of the normals]\label{lem:reflection}
For $c=\tfrac53(p-1)$ and every $\rho\in\R$, one has $X\ge0$ and
\begin{equation}\label{eq:reflection}
 (1-c)X\le X_0-2c\rho(p^4-1-\delta)+2cp^4\rho^2 Z,\qquad
 X_0=\tfrac12[3\delta+Q(1+\delta)(\en-\delta)] .
\end{equation}
\end{lem}
\begin{proof}
For $z=x-y\ne0$, put $r=|z|$, $e=z/r$, $R_e=\id-2e\otimes e$ and
$T=\nu_x-R_e\nu_y$. Write
\[
 b_x=\frac{z\cdot\nu_x}{r^2},\qquad
 b_y=-\frac{z\cdot\nu_y}{r^2},\qquad
 b=b_x-b_y=\frac{T\cdot e}{r}.
\]
For $j=-2,0,2$,
\[
 \diver(r^jR_e)=\nabla r^j-2\diver(r^{j-2}z\otimes z)
 =-(j+6)r^{j-2}z .
\]
This holds distributionally since the inner boundary term is
$O(r^{j+3})$. Using $\diver(r^{-4}z)=4\om\delta_0$ gives
\begin{equation}\label{eq:reflection-kernels}
 \begin{array}{c|cccc}
 L_0 & K\id & KR_e & R_e & r^2R_e\\ \hline
 -\diver\diver L_0 & 8\om\delta_0 & 16\om\delta_0 & 12K & 32
 \end{array}
\end{equation}
with $K=r^{-2}$. For each column, let $L_\eta=L_0*\varphi_\eta$,
where $\varphi_\eta$ is a standard mollifier supported in $B_\eta$.
Two applications of the divergence theorem give
\begin{equation}\label{eq:two-divergences}
 P(\Omega)^2\EE[\nu_x\cdot L_\eta(x-y)\nu_y]
 =-\int_{\Omega\times\Omega}(\diver\diver L_\eta)(x-y)\dd x\dd y .
\end{equation}
On bounded sets $|L_\eta(z)|\le C r^{-2}$ uniformly for $0<\eta<1$.
Indeed, for $r\le2\eta$ use
$\eta^{-4}\int_{B_{3\eta}}|w|^{-2}\dd w=O(\eta^{-2})$, and for
$r>2\eta$ use $|z-w|\ge r/2$ when $|w|\le\eta$.
Thus \eqref{eq:local-kernel} permits dominated convergence on the left.
On the right, $K*\varphi_\eta\to K$ in $L^1_{\rm loc}$ and
\[
 \int_{\Omega\times\Omega}\varphi_\eta(x-y)\dd x\dd y
 =\int_{\R^4}\varphi_\eta(z)|\Omega\cap(\Omega+z)|\dd z\to|\Omega|.
\]
By \eqref{eq:scaled}, the first two columns of
\eqref{eq:reflection-kernels} and $K\nu_x\cdot(R_e-\id)\nu_y=2b_xb_y$
give
\begin{equation}\label{eq:double}
 \EE[K\nu_x\cdot\nu_y]=\frac{1}{2p^4},\qquad
 \EE[K\nu_x\cdot R_e\nu_y]=\frac1{p^4},\qquad
 \EE[b_xb_y]=\frac{1}{4p^4}.
\end{equation}
Consequently
\begin{equation}\label{eq:db}
 0\le\EE b^2\le\EE[K|T|^2]=2\EE K-2/p^4=2X/p^4 .
\end{equation}
Applying \eqref{eq:two-divergences} to the last two columns of
\eqref{eq:reflection-kernels} gives
\begin{align*}
 \EE[\nu_x\cdot R_e\nu_y]
 =&\;\frac{24D(\Omega)}{P(\Omega)^2}=\frac{1+\en}{p^4},\\
 \EE[r^2\nu_x\cdot R_e\nu_y]
 =&\;\frac{32|\Omega|^2}{P(\Omega)^2}=2 .
\end{align*}
Since $\EE r^2=2\av{|x|^2}=2(1+Z)$,
\begin{equation}\label{eq:Tmom}
 \EE|T|^2=\frac{2(p^4-1-\en)}{p^4},\qquad
 \EE[r^2|T|^2]=4Z .
\end{equation}

For fixed $x\in\sg$, the field $Y(y)=(y-x)/|y-x|^2$ satisfies
$\diver Y=2K$, $\diver_\sg Y=K+2b_y^2$ and $Y\cdot\nu_y=b_y$.
The volume and surface divergence formulas yield
\begin{equation}\label{eq:by}
 \int_\sg b_y\dd\sigma(y)=\frac{U(x)}{2p^4},\qquad
 \EE K+2\EE b_y^2=\EE[H(y)b_y].
\end{equation}
The cutoff errors in $B_\eta(x)$ are $O(\eta^2)$ and $O(\eta)$, respectively.
Write $D_H=H(x)-H(y)$ and
$V_H=\av{H^2}-\av H^2=\tfrac12\EE D_H^2$.
By symmetry, \eqref{eq:double}, \eqref{eq:by} and \eqref{eq:stationary-scaled},
\begin{align*}
 \EE[H(y)b_y]
   =&\;\EE[H(x)b_y]+\tfrac12\EE[D_H b]
    =\frac{\av{HU}}{2p^4}+\tfrac12\EE[D_H b],\\
 \av{HU}=&\;\av H(1+\delta)-V_H/Q,\qquad
 2\EE b_y^2=\EE b^2+1/(2p^4).
\end{align*}
Substitution in \eqref{eq:by} yields
\begin{equation}\label{eq:reflection-exact}
 X=X_0-\frac{1}{4Q}\EE D_H^2
   +\frac{p^4}2\EE[D_H b]-p^4\EE b^2 .
\end{equation}
Moreover,
\[
 \int_\sg r^2 b\dd\sigma(y)
 =\int_\sg (x-y)\cdot(\nu_x+\nu_y)\dd\sigma(y)=x\cdot\nu_x-1 .
\]
By antisymmetry, \eqref{eq:stationary-scaled} and \eqref{eq:EL},
\begin{equation}\label{eq:mixed}
 \EE[D_H\, r^2 b]=2\av{H\,(x\cdot\nu-1)}=2Q(\delta-\en).
\end{equation}

Fix $\rho\in\R$ and put $w=1-2c\rho r^2/(p^4Q)$.
Completing the square in \eqref{eq:reflection-exact} and using
\eqref{eq:mixed} gives
\[
 X=X_0+2c\rho(\delta-\en)
 -\frac1{4Q}\EE[(D_H-p^4Qwb)^2]
 +\frac{p^4}4\EE[(p^4Qw^2-4)b^2].
\]
By \eqref{eq:dec} and $p<6/5$,
\begin{align*}
 0<p^4Q-2c=&\;6k+(6k-\tfrac{10}3)(p-1)
 <\tfrac{97}{25}+\big(\tfrac{97}{25}-\tfrac{10}3\big)\tfrac15<4,\\
 p^4Qw^2
 =&\;p^4Q-2c+2c(1-\rho r^2)^2
   -2c\left(1-\frac{2c}{p^4Q}\right)\rho^2 r^4\\
 \le&\;4+2c(1-\rho r^2)^2 .
\end{align*}
Using $b^2\le K|T|^2$, \eqref{eq:db} and \eqref{eq:Tmom}, we conclude
\begin{align*}
 X\le&\;X_0+2c\rho(\delta-\en)
        +\tfrac12 p^4c\,\EE[K(1-\rho r^2)^2|T|^2]\\
  =&\;X_0+cX-2c\rho(p^4-1-\delta)+2cp^4\rho^2 Z .\qedhere
\end{align*}
\end{proof}

\begin{cor}[Curvature bound]\label{cor:curvature}
For $A_p=1+Q-c+Qe_p/4$ and $B_p=Q-1-2c$, we have $B_p>1/2$ and
\begin{equation}\label{eq:G}
 \frac{1-c}{2Q}G\le A_p\en-B_p\delta
 -4c\rho(p^4-1-\delta)+4cp^4\rho^2Z
 \qquad(\rho\in\R).
\end{equation}
\end{cor}
\begin{proof}
By \eqref{eq:dec} and $p<a<6/5$,
\[
 c<1/3,\qquad B_p>\tfrac{31}8(\tfrac56)^3-1-\tfrac23>\tfrac12.
\]
Substituting \eqref{eq:reflection} into \eqref{eq:ray} gives
\begin{align*}
 \frac{1-c}{2Q}G
 \le&\;(1+Q-c)\en-B_p\delta+Q\delta(\en-\delta)\\
 &\quad-4c\rho(p^4-1-\delta)+4cp^4\rho^2 Z .
\end{align*}
Now $\delta(\en-\delta)=\en^2/4-(\delta-\en/2)^2\le e_p\en/4$
by \eqref{eq:interval}.
\end{proof}

\section{Boundary moments and the spectral upper bound}\label{sec:moment}

We retain the notation of Section~\ref{sec:stab}. To bound $Z$ from
below in \eqref{eq:ray}, we compare the moments of $\sg$ with
$I=|\Omega|^{-1}\int_\Omega |y|^2\dd y$.

\begin{lem}\label{lem:mom}
We have $\delta>0$ and, for $M=p^4-1-4\en/3$,
\begin{equation}\label{eq:mom}
 M^2\le\delta\left[p^4(Z+I-1)+\tfrac13\right].
\end{equation}
\end{lem}
\begin{proof}
For $x\in\sg$ write $y=x-r\theta$, $r>0$, $\theta\in\mathbb S^3$,
and $u=\theta\cdot\nu_x$. Since
$|y-(x-\nu_x)|^2-1=r(r-2u)$, the tangent ball $B_x=B_1(x-\nu_x)$
gives a nonnegative measure
\begin{equation}\label{eq:measure}
 \dd\mu=(r-2u)\big(\chi_\Omega(y)-\chi_{B_x}(y)\big)
       \frac{\dd r\dd S_\theta\dd\sigma(x)}{\om}\ge0 .
\end{equation}
Under normalized surface measure on $\mathbb S^3$, $u$ has density
$2\sqrt{1-u^2}/\pi$. Since $\HH^3(\mathbb S^3)=4\om$, Euler's beta integral
gives the ball contributions
\begin{align*}
 \frac1\om\int_{\mathbb S^3}\int_0^{2u_+}r^j(r-2u)\dd r\dd S_\theta
 =&\;-\frac{2^{j+5}}{\pi(j+1)(j+2)}
       \int_0^1 t^{j+2}\sqrt{1-t^2}\dd t\\
 =&\;-\frac{2^{j+4}\mathrm B((j+3)/2,3/2)}{\pi(j+1)(j+2)}
 =\begin{cases}
 -1,&j=0,\\
 -1/3,&j=2,4.
 \end{cases}
\end{align*}
For $j=0,2,4$, put
\[
 J_j=\frac1\om\int_\sg\int_\Omega
      \big(r^{j-2}-2r^{j-4}(x-y)\cdot\nu_x\big)\dd y\dd\sigma(x).
\]
All three integrands are $O(r^{-3})$ at the origin and hence locally integrable.
For fixed $y\in\Omega$ the field $(x-y)/r^2$ has divergence $2/r^2$
and flux $O(\rho^2)$ across $\partial B_\rho(y)$. By \eqref{eq:scaled},
\eqref{eq:EL} and $\av x=\av\nu=0$, $\av{x\cdot\nu}=1$,
\begin{align*}
 J_0=&\;\av{U+\partial_\nu U}=\delta-1,\\
 J_2=&\;p^4-\frac{2}{\om P(\Omega)}
       \int_\Omega\int_\sg\frac{(x-y)\cdot\nu_x}{r^2}\dd S_x\dd y
      =p^4-\frac{8D(\Omega)}{\om P(\Omega)}
      =p^4-\tfrac43(1+\en),\\
 J_4=&\;p^4(\av{|x|^2}+I-2)=p^4(Z+I-1).
\end{align*}
Using $\dd y=r^3\dd r\dd S_\theta$ in \eqref{eq:measure} now yields
\[
 \int\dd\mu=\delta,\qquad \int r^2\dd\mu=M,\qquad
 \int r^4\dd\mu=p^4(Z+I-1)+1/3 .
\]
Since $1+p-p^2/k$ decreases for $p\ge1$, \eqref{eq:interval} gives
\begin{equation}\label{eq:Mp}
 e_p\le (2-1/k)(p-1)<\tfrac12(p-1),\qquad
 M\ge M_p:=p^4-1-\tfrac43 e_p>\tfrac{10}3(p-1).
\end{equation}
Thus $\mu\ne0$, so $\delta>0$. Cauchy--Schwarz in $L^2(\mu)$ gives
\eqref{eq:mom}.
\end{proof}

\begin{lem}\label{lem:radial}
The volume moment satisfies
\begin{equation}\label{eq:radial}
 I\le \tfrac23 p^{4/3}\left(1+\tfrac{11}6 Z\right).
\end{equation}
\end{lem}
\begin{proof}
The map $T(x)=|x|^{1/2}x$ stretches radial and transverse directions
by $3\sqrt r/2$ and $\sqrt r$ at $r=|x|>0$. For
$w=x\cdot\nu/r$ on $\sg$ (zero at the origin),
\[
 J_4T=\tfrac32 r^2,\qquad
 J_\sg T=|\operatorname{cof}(DT)\nu|=r^{3/2}\sqrt{(9-5w^2)/4}.
\]
The area formula gives $|T(\Omega)|=\tfrac32p^4\om I$. The map $T$
is a homeomorphism and is a diffeomorphism off $0$. For almost every
$\rho>0$,
\[
 P(T(\Omega)\setminus\overline B_\rho)
 \le\int_{\sg\cap\{|T|>\rho\}}J_\sg T\dd S+4\om\rho^3 .
\]
Letting $\rho\downarrow0$ and using lower semicontinuity yields
$P(T(\Omega))\le\int_\sg J_\sg T\dd S$.
Since $P(\Omega)=4p^4\om$, isoperimetry and Cauchy--Schwarz give
\begin{align*}
 (3I/2)^{3/2}
 \le&\;\frac{p^2}4\av{r^{3/2}\sqrt{9-5w^2}}^2\\
 \le&\;\frac{p^2}4\av{r^{3/2}}
    \left(9\av{r^{3/2}}-5\av{r^{3/2}w^2}\right).
\end{align*}
Now $\av{r^{3/2}}\le(1+Z)^{3/4}$ and
$1=\av{rw}^2\le\av{r^{3/2}w^2}\av{r^{1/2}}
\le\av{r^{3/2}w^2}(1+Z)^{1/4}$. Thus
$(3I/2)^{3/2}\le(p^2/4)(1+Z)^{1/2}(4+9Z)$. By concavity,
\[
 \frac{3I}{2p^{4/3}}
 \le (1+Z)\left(1+\frac{5Z}{4(1+Z)}\right)^{2/3}
 \le 1+\tfrac{11}6Z .\qedhere
\]
\end{proof}

\begin{lem}[Control of the boundary moments]\label{lem:Z}
For $M_p$ as in \eqref{eq:Mp},
\begin{equation}\label{eq:Z}
 p^4-1-\delta\ge\tfrac9{10}M_p,\qquad
 M_p^2\le\tfrac{20}9\delta p^5 Z .
\end{equation}
\end{lem}
\begin{proof}
Since $0<x=p-1<19/100$, \eqref{eq:dec} and \eqref{eq:interval} give
\begin{equation}\label{eq:eprange}
 \tfrac{17}{11}<1/k<\tfrac{31}{20},\qquad
 0<\frac{e_p}{x}=1+p-p^2/k\le \tfrac{23}{50}-2x,\qquad
 e_p\le\tfrac18(\tfrac{23}{50})^2<\tfrac1{36}.
\end{equation}
Multiplication by $p^3$ gives
$p^3(1-3x+4x^2)=1+x^2(-2+4x+9x^2+4x^3)\le1$ for $0\le x\le1/5$.
Using $Q<4$, $e_p<1/36$ and the definitions of $A_p,B_p,M_p$
in Corollary~\ref{cor:curvature} and \eqref{eq:Mp}, we obtain
\begin{align*}
 B_p\ge&\;\tfrac{31}8(1-3x+4x^2)-1-\tfrac{10}3x
       \ge\tfrac{23}8-15x+15x^2,\\
 3A_p-4B_p=&\;6+5x+\tfrac34 Qe_p-B_p\\
 \le&\;6+5x+\tfrac1{12}-(\tfrac{23}8-15x+15x^2)
 <\tfrac{10}3+20x-15x^2,\\
 M_p/x=&\;1+p+p^2+p^3-\tfrac43 e_p/x\ge\tfrac{10}3+8x.
\end{align*}
Since $3A_p-4B_p>7-Q>0$ and $\tfrac{23}8-15x+15x^2>0$,
\begin{align*}
 \frac{3B_pM_p}{10x}-(3A_p-4B_p)\frac{e_p}x
 \ge&\;\tfrac3{10}(\tfrac{23}8-15x+15x^2)(\tfrac{10}3+8x)\\
 &\quad-(\tfrac{10}3+20x-15x^2)(\tfrac{23}{50}-2x)\\
 =&\;(1-5x)^2+\frac{41-76x}{120}+\tfrac9{10}x^2+6x^3>0 .
\end{align*}
Taking $\rho=0$ in \eqref{eq:G} and using $G\ge0$ gives
\[
 \delta\le\frac{A_pe_p}{B_p}\le\tfrac43 e_p+\tfrac1{10}M_p
 =p^4-1-\tfrac9{10}M_p .
\]
Also $p^4-1=x(1+p+p^2+p^3)<6x$, so
$\delta\le 2x/3+6x/10<4x/3$ and
$(p^4-1)/M_p=1+4e_p/(3M_p)\le6/5$.

Next, \eqref{eq:mom}, \eqref{eq:Mp} and \eqref{eq:radial} give
\[
 M_p^2\le\delta p^4(1+\tfrac{11}9p^{4/3})Z+\delta f(p^4),
 \qquad f(t)=\tfrac23t^{4/3}-t+\tfrac13 .
\]
Since $1<p^4<a^4=2$ and $f''(t)=8t^{-2/3}/27$,
for $1\le t\le2$ we have
\[
 f(t)\le-\tfrac19(t-1)+\tfrac4{27}(t-1)^2\le (t-1)^2/27,\quad
 \delta f(p^4)\le\frac{4x}{81}(6/5)^2 M_p^2\le \tfrac x{12}M_p^2.
\]
The chord bound $p^{4/3}\le1+3x/2$ on $[1,6/5]$ follows by cubing
at $6/5$. Therefore
\[
 (1-x/12)M_p^2\le\tfrac{20}9\delta p^4(1+5x/6)Z,\qquad
 p(1-x/12)-(1+5x/6)=x(1-x)/12>0 ,
\]
which proves the second inequality.
\end{proof}

\begin{lem}[Scalar estimate]\label{lem:factor}
For $1<p<a$, let
\begin{equation}\label{eq:scalar}
 F_p=\frac{p^3(p+a/(1+a))(p-1)(1+Q-c+3e_p)}
 {M_p(1+3e_p)\sqrt{(1-c)(B_p-3e_p+9cp/5)}} .
\end{equation}
With $x=p-1$,
\[
 F_p\le g(x):=\tfrac43+15x^2,\qquad
 \tfrac{49}6(a-p)^{2/3}g(x)^2\le \tfrac{24}5-10x .
\]
\end{lem}
\begin{proof}
By \eqref{eq:eprange},
\[
 r_-:=1+p-\tfrac{31}{20}p^2\le e_p/x\le
 r_+:=1+p-\tfrac{17}{11}p^2,\qquad
 M_p/x\ge D_0:=1+p+p^2+p^3-\tfrac43r_+>3.
\]
Set $L=22/13-x/3-2x^2>0$ and $V=B_p-3e_p+9cp/5$.
Since $V=Q-1-3e_p-x/3+3x^2$, \eqref{eq:dec} gives
\begin{align*}
 p^6(1-c)V-L^2
 \ge&\;P_1:=p^3(1-c)\big[\tfrac{31}8-p^3(1+3xr_++x/3-3x^2)\big]-L^2,\\
 p^3(1+Q-c+3e_p)\le&\;N_0:=\tfrac{97}{25}+p^3(1-c+3xr_+).
\end{align*}
As $1+3xr_->1-3x>0$ and $a/(1+a)<6/11$, it suffices to prove
\[
 P_1>0,\qquad P_2:=g(x)D_0(1+3xr_-)L-p^3(p+6/11)N_0>0.
\]
Indeed, \eqref{eq:scalar} then gives
$F_p\le p^3(p+6/11)N_0/[D_0(1+3xr_-)L]<g(x)$.

Substituting $p=1+x$, $c=5x/3$ and expanding gives the following
strict lower bounds for the coefficients $[x^j]P_i$.
\[
 \setlength{\arraycolsep}{4pt}
 \begin{array}{c|rrrrrrrrrrr}
 j&0&1&2&3&4&5&6&7&8&9&10\\ \hline
 P_1&1/100&1/4&-9/2&24&80&0&-250&-250&-250&-250&-250\\
 P_2&1/9&-55/18&50/3&165&-200&-1500&-900&0&0&0&0
 \end{array}
\]
For $0\le x\le0.19$, we have $x^2/(1-x)<1/20$ and
$200x+1500x^2+900x^3\le200(0.19)+1500(0.19)^2+900(0.19)^3<99$.
Thus
\begin{align*}
 P_1>&\;\tfrac1{100}+\tfrac x4(1-9x)^2
        +x^4\big(80-250x^2/(1-x)\big)>0,\\
 P_2>&\;(\tfrac13-5x)^2(1+\tfrac52x)
        +x^3(\tfrac{205}2-200x-1500x^2-900x^3)>0.
\end{align*}

For the second bound set $u=24/5-10x$ and $v=19/100-x>a-p$.
Differentiating gives
\begin{align*}
 3uvg\,\frac{\dd}{\dd x}\log\frac{u}{v^{2/3}g^2}
 =&\;-30vg+2u(g-90xv)\\
 =&\;(\tfrac{26}5-\tfrac{17}2x)(1-14x)^2
   +\tfrac{491}{150}x+\tfrac{73}{10}x^2+16x^3>0 .
\end{align*}
Thus it suffices to check $x=0$, where
\[
 (\tfrac{49}6)^3(\tfrac{19}{100})^2(\tfrac43)^6<(\tfrac{24}5)^3 . \qedhere
\]
\end{proof}

\begin{prop}[Spectral upper bound]\label{prop:upper}
Every nonspherical minimizer $F$ of $p(F)+kd(F)$ at volume $\om$
satisfies
\begin{equation}\label{eq:R}
 \lambda_F\le R(p):=\frac{(18/\pi)^{2/3}}{p^2}
 \left(\frac{a-p}{2}\right)^{4/3}\left(\frac{24}{5}-10(p-1)\right).
\end{equation}
\end{prop}
\begin{proof}
Lemma~\ref{lem:Z} gives $Z>0$. Taking
$\rho=(p^4-1-\delta)/(2p^4Z)$ in Corollary~\ref{cor:curvature} gives
\begin{equation}\label{eq:gain}
 \frac{1-c}{2Q}G
 \le A_p\en-B_p\delta-\frac{c(p^4-1-\delta)^2}{p^4Z}
 \le A_p\en-B_p\delta-\frac{81cM_p^2}{100p^4Z}.
\end{equation}
For the mean-zero field $Y(x)=(1+3e_p)x-\nu_x$, $x\in\sg$,
we have, as in \eqref{eq:ray},
\begin{align*}
 \frac{\lambda_F}{p^2}\big[(1+3e_p)^2Z+9e_p^2\big]
 =&\;\frac{\lambda_F}{p^2}\av{|Y|^2}
 \le\av{|\nabla_\sg Y|^2}\\
 =&\;G+6e_p(3-\av H)+27e_p^2
 =G+6e_pQ(\delta-\en)+27e_p^2 .
\end{align*}
Since $A_p>B_p>1/2>3e_p$ by Corollary~\ref{cor:curvature}
and \eqref{eq:eprange}, \eqref{eq:gain} yields
\begin{align*}
 \frac{(1-c)\lambda_F}{2Qp^2}(1+3e_p)^2Z
 \le&\;[A_p-3(1-c)e_p]\en+\frac{27(1-c)}{2Q}e_p^2\\
 &\quad-[B_p-3(1-c)e_p]\delta-\frac{81cM_p^2}{100p^4Z}.
\end{align*}
As $[p^3(1-c)]'=4p^2(6-5p)/3\ge0$ on $[1,6/5]$, \eqref{eq:dec} gives
\[
 \frac Q4+(1-c)\left(\frac{27}{2Q}-3\right)
 \le\frac{97}{100}+\frac{108}{31}\left(\frac65\right)^3\frac23-2<3 .
\]
By \eqref{eq:Z} and $B_p>3e_p$,
\[
 [B_p-3(1-c)e_p]\delta+\frac{81cM_p^2}{100p^4 Z}
 \ge\frac{9M_p^2}{20p^5 Z}\left(B_p-3e_p+\tfrac95cp\right).
\]
Using $\en\le e_p$ in the positive term, we obtain
\[
 \frac{(1-c)\lambda_F}{2Qp^2}(1+3e_p)^2 Z
 +\frac{9M_p^2}{20p^5 Z}\left(B_p-3e_p+\tfrac95cp\right)
 \le(1+Q-c+3e_p)e_p .
\]
The arithmetic--geometric mean inequality and $Q=6k/p^3$ give
\[
 \lambda_F\le\frac{20kp^4}{3(1-c)(B_p-3e_p+9cp/5)}
 \left[\frac{(1+Q-c+3e_p)e_p}{(1+3e_p)M_p}\right]^2 .
\]
By $6k>31/8$ and $\pi<22/7$,
\[
 \left[\frac{20\cdot2^{4/3}}{3k(18/\pi)^{2/3}}\right]^3
 <16\left(\frac{320}{31}\right)^3\left(\frac{11}{63}\right)^2
 <\left(\frac{49}6\right)^3 .
\]
Substitution of \eqref{eq:interval} and \eqref{eq:scalar}, followed by
Lemma~\ref{lem:factor}, gives
\[
 \frac{p^2\lambda_F}{(18/\pi)^{2/3}((a-p)/2)^{4/3}}
 \le \tfrac{49}6(a-p)^{2/3} F_p^2
 \le \tfrac{24}5-10(p-1).\qedhere
\]
\end{proof}

\section{Filling the edge of a boundary patch}\label{sec:fill}

Let $F$ be a nonspherical minimizer as in Lemma~\ref{lem:range}.
For a relatively open patch $L\subset\pF$ with $C^2$ relative boundary, let
\[
 t=\frac{\HH^3(L)}{P(F)}\in(0,1/2],\qquad
 \ell=\HH^2(\partial_{\pF}L).
\]
We assume that $L$ lies locally on one side of its edge and allow
unions of components with empty edge. Filling the edge in $\R^4$
produces a competitor that relates $\ell$ to $t$.

\begin{lem}\label{lem:fill}
There exist a bounded set $W$ of finite perimeter and $\eta\ge0$ such that
\begin{align}
 \frac{\ell}{P(F)}\ge&\;\frac{(18/\pi)^{1/3}}p\,\eta^{2/3},
       \label{eq:edge}\\
 p(W)\le&\;pt+\eta,\quad
 p(F\dif W)\le p(1-t)+\eta,\quad P(W;F)\le P(B_1)\eta .
       \label{eq:pieces}
\end{align}
The volume fractions
\begin{equation}\label{eq:cut}
 z=\frac{|W|}{\om},\qquad w=\frac{|W\setminus F|}{\om},\qquad
 \frac{|F\dif W|}{\om}=1-z+2w
\end{equation}
satisfy
\begin{equation}\label{eq:isocut}
 1\le 1+2w\le (pt+\eta)^{4/3}+[p(1-t)+\eta]^{4/3}.
\end{equation}
\end{lem}
\begin{proof}
Orient $[L]$ by $\partial[F]$. By Stokes' theorem, $\partial[L]$
is an integral $2$-cycle of mass $\ell$. Almgren's sharp inequality
\cite[Theorem~10]{Alm} gives a mass-minimizing integral $3$-current
$T$ in $\R^4$ with
\[
 \partial T=\partial[L],\qquad
 \mass(T)\le\frac{4\pi/3}{(4\pi)^{3/2}}\mass(\partial[L])^{3/2}
 =\frac{\ell^{3/2}}{6\sqrt\pi}.
\]
For $\ell=0$ take $T=0$. The support of $T$ is compact. Otherwise
we could choose disjoint unit balls away from $\operatorname{spt}\partial T$
centered at infinitely many points of density at least one.
Interior monotonicity \cite{Fed} would give mass at least $4\pi/3$
in each ball.
Since $P(B_1)=2\pi^2$,
\[
 \eta:=\frac{\mass(T)}{P(B_1)}
 \le\frac{(pP(B_1))^{3/2}}{6\sqrt\pi P(B_1)}
       \left(\frac{\ell}{P(F)}\right)^{3/2}
 =\sqrt{\frac\pi{18}}\,p^{3/2}\left(\frac{\ell}{P(F)}\right)^{3/2}.
\]
This proves \eqref{eq:edge}.

The cone over $[L]-T$ is a compactly supported integral $4$-current,
hence equals $[f]$ for an integer-valued $f\in L^1_c(\R^4)$.
The cone formula \cite{Fed} gives
\[
 \partial[f]=[L]-T,\qquad
 \partial[f](\iota_X\mathrm{vol})=\int f\diver X\dd x
 \quad (X\in C_c^\infty(\R^4;\R^4)).
\]
Since contraction with the volume form preserves norms,
$f\in BV_c(\R^4)$ and $|Df|=\|[L]-T\|$. Set
\[
 \theta(s)=\operatorname{dist}(s,2\mathbb Z),\qquad
 W=\{f\text{ is odd}\},\qquad
 \chi_W=\theta(f),\quad \chi_{F\dif W}=\theta(\chi_F-f).
\]
Taking $f=0$ off its compact support makes $W$ bounded. Since
$\theta$ is $1$-Lipschitz, the scalar $BV$ chain rule
\cite[Theorem~3.99]{AFP} gives
\begin{align*}
 P(W)\le&\;\mass([L]-T)\le tP(F)+\mass(T),\\
 P(F\dif W)\le&\;\mass(\partial[F]-[L]+T)\le(1-t)P(F)+\mass(T),\\
 P(W;F)\le&\;|Df|(F)=\|T\|(F)\le\mass(T).
\end{align*}
Division by $P(B_1)$ gives \eqref{eq:pieces}. Using \eqref{eq:cut} and isoperimetry,
\[
 1+2w=\frac{|W|+|F\dif W|}{\om}
 \le p(W)^{4/3}+p(F\dif W)^{4/3},
\]
which proves \eqref{eq:isocut}.
\end{proof}

When $pt+\eta$ is small, comparison with a dilation of $F\dif W$
strengthens \eqref{eq:isocut}.

\begin{lem}\label{lem:small}
For every $A\ge pt+\eta$ with $A^{4/3}\le0.36$,
\begin{equation}\label{eq:small}
 p(1-t)+\eta\ge\Phi(A,p):=(1+k)Y(A)+\frac{p-1-k+kA^2}{Y(A)},
 \qquad Y(A)=(1-A^{4/3})^{3/4}.
\end{equation}
\end{lem}
\begin{proof}
Write $G=F\setminus W$, $J=F\cap W$ and $K=W\setminus F$.
Expanding the interactions of $G\cup K$, $G\cup J$ and $J\cup K$ gives
\begin{align*}
 D(F\dif W)-D(F)
 =&\;D(K)-D(J)+\int_K v_G\dd x-\int_J v_G\dd x\\
 =&\;-D(W)+2D(K)+\int_K v_F\dd x-\int_J v_G\dd x .
\end{align*}
By $p(W)\le A$, \eqref{eq:prod} and rearrangement \cite{LL},
\[
 d(W)\ge z^3/A^2,\qquad d(K)\le w^{3/2},\qquad
 \frac{1}{D(B_1)}\int_K v_F\dd x
 \le\frac{\om w}{D(B_1)}v_{B_1}(0)=3w .
\]
Here $d(W)\ge0$ suffices when $z=0$, and $v_F\le v_{B_1}(0)=2\om$.
By \eqref{eq:cut} and isoperimetry,
$0\le w\le z\le A^{4/3}\le0.36$ and $s:=1-z+2w\ge0.64$.
Testing minimality with $s^{-1/4}(F\dif W)$ and using
\eqref{eq:pieces} gives
\begin{equation}\label{eq:H0}
 p(1-t)+\eta\ge H_0(z,w):=
 (p+kd)s^{3/4}-k\frac{d-z^3/A^2+3w+2w^{3/2}}{s^{3/4}}.
\end{equation}
Throughout $0\le w\le z\le A^{4/3}$, $z^2/A^2\le\sqrt z$. Moreover,
\[
 d>p^{-2}>7/10,\qquad z^3/A^2\le z^{3/2}\le(3/5)^3,\qquad
 \frac{p+kd}k\ge\frac{3(2k)^{1/3}}{2k}>\frac52,
\]
by \eqref{eq:interval}, \eqref{eq:dec} and
$\min_{p>0}(p+k/p^2)=3(2k)^{1/3}/2$. By convexity,
$s^{3/2}\ge\sqrt{1-z}\,(1-z+3w)\ge\tfrac45(1-z+3w)$. Using
$1-z+w\le1$ in the derivative of \eqref{eq:H0} gives
\begin{align*}
 \frac{2s^{7/4}}{3k}\partial_w H_0
 =&\;\frac{p+kd}{k}s^{3/2}
 +d-z^3/A^2-2(1-z)-w-2(1-z+w)\sqrt w\\
 \ge&\;\tfrac9{20}+5w-2\sqrt w
 =\tfrac14+5(\sqrt w-1/5)^2 .
\end{align*}
Also $\sqrt z(4-3z)$ increases on $[0,9/25]$ and is below $9/5$.
Hence
\begin{align*}
 -\frac{4(1-z)^{7/4}}{3k}\partial_z H_0(z,0)
 =&\;\frac{p+kd}{k}(1-z)^{3/2}+d-z^2(4-3z)/A^2\\
 >&\;\tfrac52(4/5)^3+\tfrac7{10}-\tfrac95>0 .
\end{align*}
Finally $kd\le1+k-p$ and $Y(A)\le1$, so
\begin{align*}
 H_0(z,w)\ge&\;H_0(z,0)\ge H_0(A^{4/3},0)\\
 =&\;pY(A)+kd\big[Y(A)-Y(A)^{-1}\big]+kA^2/Y(A)\ge\Phi(A,p).\qedhere
\end{align*}
\end{proof}

\begin{cor}\label{cor:tiny}
If $0<t\le10^{-3}$, then $\ell/P(F)\ge0.9t^{2/3}$.
\end{cor}
\begin{proof}
If $\eta<pt/2$, take $A=3pt/2<1/500$ in \eqref{eq:small}.
Then $A^{1/3}<2/15$ and $Y(A)\ge1-A^{4/3}>99/100$. Hence
\begin{align*}
 \tfrac12 pt<&\;pt-\eta\le p-\Phi(A,p)\\
 =&\;(1-Y(A))\left[1+k+\frac{1+k-p}{Y(A)}\right]-\frac{kA^2}{Y(A)}\\
 \le&\;\tfrac52 A^{4/3}<A/3=\tfrac12 pt .
\end{align*}
Thus $\eta\ge pt/2$, and \eqref{eq:edge} gives
$\ell/P(F)\ge(18/(4\pi p))^{1/3}t^{2/3}>\tfrac9{10}t^{2/3}$.
\end{proof}

To treat larger patches we quantify the energy cost of splitting
the volume into two unequal parts.

\begin{lem}\label{lem:imbalance}
Let $A,Y\ge0$ satisfy $A^{4/3}+Y^{4/3}=1$. Set
\[
 x=\left(\frac{Y-A}{Y+A}\right)^2,\qquad
 H(x)=\left[\frac{(1+\sqrt x)^{4/3}+(1-\sqrt x)^{4/3}}{2}\right]^{3/4}.
\]
The excess energy $\mathcal D(A,Y):=A+Y-1-k+k(A^2+Y^2)$ satisfies
\begin{equation}\label{eq:imbalance}
 \begin{aligned}
 \mathcal D(A,Y)\ge&\;\tfrac{53}{500}x(1-x)
       &&(0\le x\le1),\\
 \mathcal D(A,Y)\ge&\;\tfrac12(a-A-Y)
       &&(0\le x\le7/100).
 \end{aligned}
\end{equation}
\end{lem}
\begin{proof}
Since $1=2^{-1/3}[(A+Y)H(x)]^{4/3}$,
\begin{equation}\label{eq:sumXY}
 A+Y=\frac a{H(x)},\qquad A^2+Y^2=\frac{a^2(1+x)}{2H(x)^2}.
\end{equation}
To prove positivity of the Taylor coefficients of $H$, we use
the binomial expansion
\[
 B(x)=H(x)^{4/3}=\sum_{j\ge0}a_jx^j,\qquad
 a_j=\binom{4/3}{2j}>0 .
\]
Monotone convergence gives $\sum_{j\ge1}a_j=2^{1/3}-1<1$.
Expanding $B^{3/4}$ and $B^{3/2}$ in powers of $B-1$ thus gives
absolutely convergent series $H=\sum h_jx^j$, $H^2=\sum b_jx^j$
for $|x|\le1$.
For $0\le v<1$, differentiation gives
\begin{align*}
 3\frac{\dd^2}{\dd v^2}H(v^2)
 =&\;\frac{2B(v^2)[(1+v)^{-2/3}+(1-v)^{-2/3}]
 -[(1+v)^{1/3}-(1-v)^{1/3}]^2}{4B(v^2)^{5/4}}\\
 =&\;\frac{[(1+v)+(1-v)]^2}{4(1-v^2)^{2/3}B(v^2)^{5/4}}=:C(v^2),\\
 \frac{C'(x)}{C(x)}=&\;\frac{\tfrac23 B(x)-\tfrac54(1-x)B'(x)}{(1-x)B(x)}.
\end{align*}
For $j\ge1$,
\[
 \frac{(j+1)a_{j+1}}{ja_j}
 =\frac{(2j-4/3)(2j-1/3)}{2j(2j+1)}<1 .
\]
Consequently
\begin{align*}
 (1-x)B=&\;1-\tfrac79x-\sum_{j\ge2}(a_{j-1}-a_j)x^j,\\
 \tfrac23B-\tfrac54(1-x)B'
 =&\;\tfrac7{18}+\sum_{j\ge1}\left[\tfrac23a_j+
   \tfrac54(ja_j-(j+1)a_{j+1})\right]x^j.
\end{align*}
The geometric series gives positive coefficients for $C'/C$.
Thus $C(x)=\exp(\int_0^x (C'/C)(v)\dd v)$ has positive coefficients, and
$6j(2j-1)h_j=[x^{j-1}]C>0$ for $j\ge1$.

Since $b_j\ge2h_j$ for $j\ge1$ and $ka^2/2=k+1-a$,
\eqref{eq:sumXY} gives
\begin{align*}
 H^2\mathcal D(A,Y)
 =&\;aH+\tfrac12ka^2(1+x)-(1+k)H^2\\
 =&\;c_1x-\sum_{j\ge2}c_jx^j,\qquad
 c_j=(1+k)b_j-ah_j>0\quad(j\ge2).
\end{align*}
At $x=1$ the left side vanishes, so
$\displaystyle c_1=ah_1+ka^2/2-(1+k)b_1=\sum_{j\ge2}c_j$.
For $0<x<1$,
\begin{align*}
 \frac{H^2\mathcal D(A,Y)}{x(1-x)}
 =&\;\sum_{j\ge2}c_j(1+x+\cdots+x^{j-2})\\
 \ge&\;c_1+(c_1-c_2)x+(c_1-c_2-c_3)x^2 .
\end{align*}
The identities $4BH'=3HB'$ and $2B(H^2)'=3H^2B'$ give
\[
 4j h_j=\sum_{i=1}^j(7i-4j)a_i h_{j-i},\qquad
 2j b_j=\sum_{i=1}^j(5i-2j)a_i b_{j-i}.
\]
Starting from $h_0=b_0=1$, we obtain
\[
 h_1=\tfrac16,\quad h_2=\tfrac7{648},\quad
 b_1=\tfrac13,\quad b_2=\tfrac4{81},\quad b_3=\tfrac{28}{2187}.
\]
In particular, by \eqref{eq:dec},
\[
 c_1=\frac{4-a-a^2}{6(1+a)}>0.106,\quad
 c_2<1.65\cdot\tfrac4{81}-1.189\cdot\tfrac7{648}<0.069,\quad
 c_3<1.65\cdot\tfrac{28}{2187}<0.022 .
\]
Since $H(1)=a$, positivity of the remaining coefficients gives
\[
 H^2\le1+x/3+(\sqrt2-4/3)x^2,\qquad
 H^2-H\le x\left(\tfrac16+\tfrac{25}{648}x+\tfrac1{40}x^2\right).
\]
For the latter inequality use
$\sqrt2-a-1/6-25/648<1/40$. Hence
\[
 0.106+0.037x+0.015x^2\ge0.106H^2 .
\]
For $0\le x\le0.07$ we also have
\[
 (1-x)(0.106+0.037x)\ge0.93(0.106+0.037\cdot0.07)
 >\tfrac{1.19}{2}\left(\tfrac16+\tfrac{25}{648}\cdot0.07+
 \tfrac{0.07^2}{40}\right).
\]
Together with $H^2(a-A-Y)=a(H^2-H)$ these bounds prove
\eqref{eq:imbalance}, including the endpoints by continuity.
\end{proof}

\begin{cor}\label{cor:psi}
For $t,\eta$ as in Lemma~\ref{lem:fill}, set
$x=p^2(1-2t)^2/(p+2\eta)^2\le(1-2t)^2$. Then
\begin{equation}\label{eq:psi}
 2\eta\ge a-p-\Psi(x)p^2(1-2t)^2,\qquad
 \Psi(x)=
 \begin{cases}
 H(x)(H(x)-1)/(ax),&0<x\le1,\\
 1/(6a),&x=0.
 \end{cases}
\end{equation}
Moreover,
\begin{equation}\label{eq:psivals}
 \Psi(x)\le \frac{1+x/3}7\qquad(0\le x\le1).
\end{equation}
\end{cor}
\begin{proof}
Since $H(0)=1$ and $H'(0)=1/6$, $\Psi$ is continuous at zero.
Applying \eqref{eq:sumXY} after normalizing the two terms in
\eqref{eq:isocut} gives $p+2\eta\ge a/H(x)$. Hence
\[
 a-p-2\eta\le a-\frac a{H(x)}
 =\Psi(x)x\left(\frac{a}{H(x)}\right)^2
 \le\Psi(x)p^2(1-2t)^2.
\]
The series for $\Psi$ has nonnegative coefficients, so convexity gives
$\Psi(x)\le(1-x)/(6a)+(a-1)x\le(1+x/3)/7$.
\end{proof}

We now combine the energy comparison \eqref{eq:small} with
\eqref{eq:imbalance} to bound the filling area.

\begin{lem}\label{lem:globalprofile}
Every filling as in Lemma~\ref{lem:fill} satisfies
\[
 \eta\ge \tfrac1{10}t^{3/4}(1-2t)^2\qquad (10^{-3}\le t\le 3/8).
\]
\end{lem}
\begin{proof}
Suppose $\eta\le m=m(t):=t^{3/4}(1-2t)^2/10$. Then
\[
 m'(t)=\tfrac1{40}t^{-1/4}(1-2t)(3-22t),\qquad
 m\le m(3/22)<\tfrac1{80},\qquad
 pt+m<1.19\cdot\tfrac38+\tfrac1{80}<0.36^{3/4}.
\]
Put $A(r)=rt+m$, $B(r)=r(1-t)+m$. By \eqref{eq:isocut},
\[
 A(0)^{4/3}+B(0)^{4/3}=2m^{4/3}<1\le A(p)^{4/3}+B(p)^{4/3}.
\]
Strict monotonicity gives a unique $r_0\in(0,p]$ with
$A(r_0)^{4/3}+B(r_0)^{4/3}=1$. Hence
$1\le A(r_0)+B(r_0)=r_0+2m\le a$ by \eqref{eq:sumXY}.
For $r_0\le r\le p$, let $Y_r=Y(A(r))$ as in \eqref{eq:small}. Then
\[
 Y_r\le B(r),\qquad q=-Y'(A(r))=(A(r)/Y_r)^{1/3}<1,\qquad
 q^3\ge A(r)\ge t(r+2m)\ge t .
\]
By concavity,
\[
 Y_r^{-1}-1=(1+q^4)^{3/4}-1
 \ge(2^{3/4}-1)q^4\ge \tfrac23tq .
\]
Since $Y_r'=-tq$ and $2k<4/3$, the function
\[
 J(r)=Y_r[\Phi(A(r),r)-B(r)]=(1+k)Y_r^2+r-1-k+kA(r)^2-Y_rB(r)
\]
satisfies
\begin{align*}
 J'(r)=&\;1-Y_r+tY_r[1-q-2kq(1-q^2)]+tq(B(r)-Y_r)\\
 \ge&\;\tfrac13tY_r(3-5q+4q^3)>0 ,
\end{align*}
because $\max_{[0,1]}(5q-4q^3)=(10/3)\sqrt{5/12}<3$.
Now \eqref{eq:small} gives
$\Phi(A(p),p)\le p(1-t)+\eta\le B(p)$, so $J(r_0)\le J(p)\le0$.
Substituting $A=A(r_0)$ and $Y=Y_{r_0}=B(r_0)$ yields
\begin{equation}\label{eq:fillcompare}
 2m\ge \mathcal D(A,Y)=A+Y-1-k+k(A^2+Y^2).
\end{equation}

For $10^{-3}\le t\le1/20$, $1\le r_0+2m\le a$ and the mean value
theorem give
\[
 t+0.9m\le A\le 1.19t+m(1/20)<0.07,\qquad
 1-Y\le \tfrac34(1-0.07^{4/3})^{-1/4}A^{4/3}.
\]
Since $(3/4)(1+2k)(1-0.07^{4/3})^{-1/4}<7/4$,
\eqref{eq:fillcompare} implies
\begin{align*}
 2m\ge&\;A+kA^2-(1+2k)(1-Y)\\
 \ge&\;A-\tfrac74A^{4/3}+\tfrac35t^2
 \ge t+0.9m-\tfrac74(t+0.9m)^{4/3}+\tfrac35t^2 .
\end{align*}
The last step uses $1-(7/3)(0.07)^{1/3}>0$. With $v=t^{1/4}$,
$t+0.9m\le v^3(v+0.09)$ and $(1-2t)^2\le1-3.8t$, so
\[
 1\le\frac{1.1m}{t}+\tfrac74(v+0.09)^{4/3}-0.6v^4
 \le\frac{0.11}{v}+\tfrac74(v+0.09)^{4/3}-0.4v^3-0.6v^4 .
\]
Here $1/6\le v\le0.475$. On this interval the upper bound has second derivative
\[
 \frac{0.22}{v^3}+\tfrac79(v+0.09)^{-2/3}-2.4v-7.2v^2
 \ge\frac{0.22}{0.475^3}+\tfrac79-2.4\cdot0.475-7.2\cdot0.475^2>0.
\]
At both endpoints $v\in\{1/6,0.475\}$ we have
\[
 (7/4)^3(v+0.09)^4<(1-0.11/v+0.4v^3+0.6v^4)^3 .
\]
Convexity therefore bounds the expression strictly below $1$
throughout the interval, a contradiction.

For $1/20\le t\le3/8$, write $b=(1-2t)^2>0$ and
$x=b[r_0/(r_0+2m)]^2$. Since $1\le r_0+2m\le a$,
\[
 3.3m<\frac{4(79/80)m}{1.19}
 \le 1-\frac xb=\frac{4m}{r_0+2m}\left(1-\frac m{r_0+2m}\right)
 \le4m<\tfrac1{20}.
\]
Using $x+b\ge1.95b$ and $m=t^{3/4}b/10$ gives
\begin{align*}
 \frac{x(1-x)}b
 =&\;4t(1-t)+(1-x/b)(x+b-1)\\
 \ge&\;4t(1-t)+3.3m\cdot1.95b-4m\\
 \ge&\;t^{3/4}\big[4t^{1/4}(1-t)+0.64b^2-0.4b\big].
\end{align*}
The bracket is concave, since its second derivative is
\[
 -\tfrac34t^{-7/4}-\tfrac54t^{-3/4}+30.72(1-2t)^2-3.2<0.
\]
Indeed, $t^{7/4}(1-2t)^2$ is maximal at $7/30$ and
$30.72(7/30)^{7/4}(8/15)^2<3/4$.
At $t=1/20$ and $3/8$,
\[
 4^4t(1-t)^4>\big(100/53-0.64b^2+0.4b\big)^4 .
\]
Thus the bracket exceeds $100/53$ throughout the interval.
Combining \eqref{eq:fillcompare} and \eqref{eq:imbalance}, we obtain
\[
 2m\ge\mathcal D(A,Y)\ge\tfrac{53}{500}x(1-x)>
 \tfrac{53}{500}\tfrac{100}{53}t^{3/4}b=2m.\qedhere
\]
\end{proof}

The factor $(1-2t)^2$ vanishes at equal fission. For $t$ close to
$1/2$ we instead test minimality with both pieces of the partition of $F$.

\begin{lem}\label{lem:tail}
For $1.17\le p<a$ and $3/8\le t\le1/2$ we have
\begin{equation}\label{eq:tail}
 \eta\ge\tfrac16(a-p).
\end{equation}
\end{lem}
\begin{proof}
Assume $\eta<(a-p)/6<1/300$.
For $u=|F\cap W|/\om$, the inclusions
$F\cap W\subset W$, $F\setminus W\subset F\dif W$ and
\eqref{eq:pieces} give
\[
 \max(u,1-u)\le [p(1-t)+\eta]^{4/3}
 <\left(\tfrac58 p+\tfrac16(a-p)\right)^{4/3}
 <\left(\tfrac58a\right)^{4/3}<\tfrac7{10}.
\]
Zero extension from $F$ and the interior trace formula
\cite[Theorem~3.87 and Corollary~3.89]{AFP} give
\[
 P(F\cap W)=P(W;F)+\int_{\pF}\operatorname{Tr}_F\chi_W\dd S .
\]
The complementary trace is $1-\operatorname{Tr}_F\chi_W$.
Both traces are nonnegative, so addition gives
\begin{equation}\label{eq:trace}
 P(F\cap W)+P(F\setminus W)=P(F)+2P(W;F).
\end{equation}
Thus by isoperimetry and \eqref{eq:pieces},
\begin{equation}\label{eq:two1}
 2\eta\ge S_{3/4}(u)-p,\qquad S_j(u)=u^j+(1-u)^j.
\end{equation}
For either piece $G$ of volume $r\om$, comparison with $r^{-1/4}G$
yields
\[
 p(G)+kd(G)\ge r^{3/2}(p+kd)+(1-r^{3/4})p(G)
             \ge r^{3/4}+(p+kd-1)r^{3/2}.
\]
The sum of the left sides is at most $p+kd+2\eta$ by \eqref{eq:trace}
and positivity of the mutual interaction. Since $p+kd-1\le k$,
\begin{equation}\label{eq:two2}
 2\eta\ge S_{3/4}(u)-1-(p+kd-1)(1-S_{3/2}(u))
 \ge S_{3/4}(u)-1-k(1-S_{3/2}(u)).
\end{equation}
For $A=u^{3/4}$ and $Y=(1-u)^{3/4}$ we have
\[
 \frac{\max(A,Y)}{\min(A,Y)}
 <\left(\frac73\right)^{3/4}<2,\qquad
 x=\left(\frac{Y-A}{Y+A}\right)^2<\frac19 .
\]
By \eqref{eq:two2} and \eqref{eq:imbalance},
\[
 \tfrac{53}{500}x(1-x)\le S_{3/4}(u)-1-k(1-S_{3/2}(u))
 \le2\eta<\tfrac1{150}<\tfrac{53}{500}(0.07)(0.93).
\]
Since $x(1-x)$ increases on $[0,1/9]$, we have $x<7/100$.
Adding \eqref{eq:two1} to twice \eqref{eq:two2} and applying the
second bound in \eqref{eq:imbalance} gives
\[
 6\eta\ge S_{3/4}(u)-p+2\mathcal D(A,Y)
 \ge S_{3/4}(u)-p+a-S_{3/4}(u)=a-p ,
\]
contrary to the assumption.
\end{proof}

\section{The spectral lower bound and uniqueness at the fission mass}\label{sec:compare}

We convert the estimates for boundary patches into a Poincar\'e
inequality on $\pF$. For a nonnegative Borel weight $w$ on
$(0,1/2]$, set
\[
 \mathcal N(w)^2:=
 \int_0^{1/2}\int_0^{1/2}\min(t,r)^2w(t)w(r)\dd t\dd r .
\]

\begin{lem}\label{lem:lower}
Suppose $0<w<\infty$, $\int_0^{1/2}tw(t)\dd t<\infty$ and, for some
$\lambda>0$, every patch as in Lemma~\ref{lem:fill} satisfies
\begin{equation}\label{eq:profile}
 w(t)\left(\frac{\HH^2(\partial_{\pF}L)}{P(F)}\right)^2\ge\lambda,
 \qquad t=\frac{\HH^3(L)}{P(F)}\in(0,1/2].
\end{equation}
Then $\pF$ is connected and $\lambda\le\lambda_F\mathcal N(w)$.
\end{lem}
\begin{proof}
If $\pF$ were disconnected, a component of area at most $P(F)/2$
would have empty edge, contrary to \eqref{eq:profile}.
For $h\in C^3(\pF)$ choose a median $b$ with respect to
$\dd\sigma_F=\dd S/P(F)$. For either sign of $f=\pm(h-b)$,
\[
 \mu(s)=\sigma_F\{f>s\}\le1/2\qquad(s>0).
\]
If $M=\max f\le0$, then $f_+=0$. Otherwise every regular
level $0<s<M$ is nonempty by connectedness and the median property.
The patch $\{f>s\}$ lies locally on one side of its $C^2$ edge
$\{f=s\}$. Cauchy--Schwarz and \eqref{eq:profile} give
\begin{equation}\label{eq:ED}
 \underbrace{\frac1{P(F)}\int_{f=s}|\nabla_{\pF} f|\dd\HH^2}_{E(s)}
 \underbrace{\frac1{P(F)}\int_{f=s}\frac{\dd\HH^2}{|\nabla_{\pF} f|}}_{D(s)}
 \ge\frac{\lambda}{w(\mu(s))}.
\end{equation}
Let $\mathcal R$ be the set of regular values in $(0,M)$.
By compactness and Sard's theorem it is open and has full measure.
On each of its component intervals $I$, coarea gives
\[
 \mu(s_1)-\mu(s_2)=\int_{s_1}^{s_2}D(s)\dd s,\qquad
 s_1<s_2,\quad s_1,s_2\in I .
\]
Here $D>0$, so $\mu$ is strictly decreasing on $I$ and the
intervals $\mu(I)$ are disjoint. For every nonnegative Borel $\varphi$,
\begin{equation}\label{eq:change}
 \int_{\mathcal R}\varphi(\mu(s))D(s)\dd s
 =\sum_I\int_{\mu(I)}\varphi(t)\dd t
 \le\int_0^{1/2}\varphi(t)\dd t .
\end{equation}
This change of variables requires no absolute continuity across
critical values. By \eqref{eq:ED} and two applications of \eqref{eq:change},
\[
 \frac1{E(s)}\le\frac{w(\mu(s))D(s)}{\lambda},\qquad
 \iint_{\mathcal R^2}\frac{\min\{\mu(s),\mu(r)\}^2}{E(s)E(r)}\dd s\dd r
 \le \frac{\mathcal N(w)^2}{\lambda^2}.
\]
Layer cake, Cauchy--Schwarz and coarea now give
\begin{align*}
 \int_{\pF}f_+^2\dd\sigma_F
 =&\;\iint_{\mathcal R^2}\min\{\mu(s),\mu(r)\}\dd s\dd r\\
 \le&\;\frac{\mathcal N(w)}\lambda\int_{\mathcal R} E(s)\dd s
 =\frac{\mathcal N(w)}\lambda\int_{\{f>0\}}|\nabla_{\pF} f|^2\dd\sigma_F .
\end{align*}
Summing over both signs,
\[
 \lambda\int_{\pF}\left|h-\int_{\pF}h\dd\sigma_F\right|^2\dd\sigma_F
 \le\lambda\int_{\pF}|h-b|^2\dd\sigma_F
 \le\mathcal N(w)\int_{\pF}|\nabla_{\pF} h|^2\dd\sigma_F .
\]
The conclusion follows from \eqref{eq:lambda} by density of $C^3$
functions in $H^1$ on the compact $C^{3,\beta}$ hypersurface.
\end{proof}

We now construct a weight for the right side of \eqref{eq:R}.
By Tonelli's theorem,
\begin{equation}\label{eq:int}
 \mathcal N(w)^2=
 \int_0^{1/2}\int_0^{1/2}
 \left(\int_{\max(x,y)}^{1/2} w(t)\dd t\right)^2\dd x\dd y .
\end{equation}
Thus $\mathcal N$ is subadditive by Minkowski's inequality, and
$\mathcal N(w)\le\int_0^{1/2}tw(t)\dd t$ since $\min(t,r)^2\le tr$.

\begin{lem}[Choice of weight]\label{lem:chooseweight}
Let $F$ be a nonspherical minimizer as in Lemma~\ref{lem:range}.
With $R(p)$ as in \eqref{eq:R}, set
\begin{equation}\label{eq:rbound}
 B=\tfrac{74}5-10p,\qquad C=B[5(a-p)]^{4/3}.
\end{equation}
There is a positive weight $w=w_0+w_1+w_2$ satisfying
\eqref{eq:profile} with $\lambda=R(p)$ and $\int_0^{1/2}tw(t)\dd t<\infty$.
The three summands are given by \eqref{eq:tinycost},
\eqref{eq:leftweight} and \eqref{eq:rightweight}.
\end{lem}
\begin{proof}
By \eqref{eq:edge}, a sufficient condition for \eqref{eq:profile} is
\begin{equation}\label{eq:dominate}
 w(t)(2\eta)^{4/3}\ge B(a-p)^{4/3}.
\end{equation}
For $0<t\le10^{-3}$ we use Corollary~\ref{cor:tiny} directly.
By \eqref{eq:dec} and $(18/\pi)^{1/3}<(180/31)^{1/3}<9/5$,
\[
 R(p)<(\tfrac95)^2(\tfrac{19}{200})^{4/3}\tfrac{24}5
 <\tfrac89(\tfrac9{10})^2\le\frac8{9t^{4/3}}\left(\frac{\ell}{P(F)}\right)^2 .
\]
Thus we may take
\begin{equation}\label{eq:tinycost}
 w_0(t)=\frac{8}{9t^{4/3}}\mathbf1_{(0,10^{-3}]}(t),\qquad
 \mathcal N(w_0)\le\int_0^{10^{-3}}t w_0(t)\dd t=\frac1{75}.
\end{equation}

To apply \eqref{eq:dominate} on the remaining interval, choose
$\zeta>0$ and $s$ by
\begin{equation}\label{eq:splitting}
 \zeta^2(1+\zeta^2/3)=\frac{5(a-p)}{p^2},\qquad
 s=\min\{3/8,(1-\zeta)/2\}.
\end{equation}
The left side increases from zero and exceeds $5\cdot0.19$ at $7/8$.
Thus $\zeta<7/8$ and $s>1/16$. On $(10^{-3},s]$ Lemma~\ref{lem:globalprofile}
gives \eqref{eq:dominate} with
\begin{equation}\label{eq:leftweight}
 w_1(t)=\frac{C\mathbf1_{(0,s]}(t)}{t(1-2t)^{8/3}}
 \quad(0<t<1/2),\qquad w_1(1/2)=0.
\end{equation}
For $\zeta\ge1/4$ and $s\le t\le1/2$, the variable
$v=(1-2t)/\zeta$ lies in $[0,1]$. The argument of $\Psi$ in
Corollary~\ref{cor:psi} is at most $(1-2t)^2\le\zeta^2$.
Thus \eqref{eq:psi}--\eqref{eq:psivals} and \eqref{eq:splitting} give
\[
 2\eta\ge a-p-\frac{1+\zeta^2/3}{7}p^2\zeta^2 v^2
        =(a-p)(1-5v^2/7).
\]
For $\zeta<1/4$, we have $s=3/8$ and
$a-p<\sqrt2(1+1/48)/80<1/55$, hence $p>1.17$.
By \eqref{eq:tail}, $2\eta\ge(a-p)/3$ on $[s,1/2]$.
Thus $w=w_0+w_1+w_2$ satisfies \eqref{eq:profile} with
\begin{equation}\label{eq:rightweight}
 w_2(t)=B
 \begin{cases}
 0,&0<t<s,\\
 (1-5v^2/7)^{-4/3},&s\le t\le1/2,\quad\zeta\ge1/4,\\
 3^{4/3},&s\le t\le1/2,\quad\zeta<1/4 .
 \end{cases}
\end{equation}
This weight is positive and finite on $(0,1/2]$, with
$tw(t)=O(t^{-1/3})$ at zero.
\end{proof}

\begin{lem}[Norm of the weight]\label{lem:normweight}
For the weight of Lemma~\ref{lem:chooseweight},
\begin{equation}\label{eq:necessary}
 \mathcal N(w_1+w_2)^2<\tfrac{24}{25}.
\end{equation}
\end{lem}
\begin{proof}
We use $B,C$ from \eqref{eq:rbound} and $s,\zeta$ from \eqref{eq:splitting}.
For $0<r\le s$ the substitution $y=1-2t$ gives
\begin{equation}\label{eq:LA}
 \begin{aligned}
 L(r)=&\;\int_0^r t w_1(t)\dd t=\tfrac3{10}C\big[(1-2r)^{-5/3}-1\big],\\
 A(r)=&\;\int_0^r t^2 w_1(t)\dd t
 =\tfrac3{20}C\big[(1-2r)^{-5/3}-\tfrac52(1-2r)^{-2/3}+\tfrac32\big].
 \end{aligned}
\end{equation}
For $0<r<s$, substitution of $t=ru$ and symmetrization give
\begin{align*}
 \frac{A(r)}{rL(r)}
 =&\;\frac{\int_0^1 u(1-2ru)^{-8/3}\dd u}{\int_0^1 (1-2ru)^{-8/3}\dd u},\\
 \frac{\dd}{\dd r}\frac{A(r)}{rL(r)}
 =&\;\frac{8}{3}
 \frac{\displaystyle\int_0^1\!\int_0^1
 (u-v)^2[(1-2ru)(1-2rv)]^{-11/3}\dd u\dd v}
 {\displaystyle\left[\int_0^1(1-2ru)^{-8/3}\dd u\right]^2}\ge0 .
\end{align*}
By continuity at $s$ and $L'(r)=rw_1(r)$ on $(0,s)$,
\[
 \mathcal N(w_1)^2=2\int_0^s A(r)w_1(r)\dd r
 \le\frac{2A(s)}{sL(s)}\int_0^s L(r)L'(r)\dd r=\frac{A(s)L(s)}s .
\]
Since the supports of $w_1$ and $w_2$ meet only at $s$, the mixed
integral is $A(s)W$ with $W=\int_s^{1/2}w_2(t)\dd t$. Thus
\begin{equation}\label{eq:Nbound}
 \mathcal N(w_1+w_2)^2\le A(s)\big[L(s)/s+2W\big]+\mathcal N(w_2)^2.
\end{equation}

To bound $\mathcal N(w_2)$, note that $w_2$ is nonincreasing on
$[s,1/2]$. Each nonempty set $\{w_2>y\}$ for $y\ge0$ is therefore
an interval starting at $s$. For $0\le l\le1/2-s$,
\begin{equation}\label{eq:Nconstant}
 \mathcal N(\mathbf1_{[s,s+l]})^2
 =2\int_0^l(s+u)^2(l-u)\dd u
 =l^2(s^2+2sl/3+l^2/6)\le l^2(s+l/\sqrt6)^2.
\end{equation}
For $l(y)=|\{w_2>y\}|$, Minkowski's inequality in \eqref{eq:int}
and $l(y)^2=2\int_{\{w_2>y\}}(t-s)\dd t$ give
\begin{equation}\label{eq:Nright}
 \mathcal N(w_2)\le\int_0^\infty[sl(y)+l(y)^2/\sqrt6]\dd y
 =sW+\sqrt{2/3}\int_s^{1/2}(t-s)w_2(t)\dd t .
\end{equation}

If $\zeta<1/4$, then $w_2$ is constant on $[s,1/2]$.
In this case $s=3/8$, $p>1.17$ and
\[
 B<\tfrac{31}{10},\qquad
 C<\tfrac{31}{10}\cdot11^{-4/3}<\tfrac{13}{100}.
\]
By \eqref{eq:LA} and $4^{2/3}<51/20$,
\[
 L(s)=\tfrac3{10}C(4\cdot4^{2/3}-1)<\tfrac9{25},\qquad
 A(s)=\tfrac9{40}C(4^{2/3}+1)<\tfrac5{48}.
\]
By \eqref{eq:Nconstant} with $l=1/8$,
$W=3^{4/3}B/8<17/10$ and
$\mathcal N(w_2)^2=(67/384)W^2$. Thus \eqref{eq:Nbound} gives
\[
 \mathcal N(w_1+w_2)^2
 <\tfrac5{48}\left(\tfrac{24}{25}+\tfrac{17}5\right)
 +\tfrac{67}{384}\left(\tfrac{17}{10}\right)^2
 =\tfrac{24}{25}-\tfrac{61}{38400}.
\]

For $1/4\le\zeta<7/8$ we estimate each term in \eqref{eq:Nbound}
in terms of $\zeta$. We first show that
\begin{equation}\label{eq:UV}
 B\le3+\tfrac52\zeta^2,\qquad
 C\zeta^{-8/3}\le5+\tfrac52\zeta^2 .
\end{equation}
Set $T(q)=q+q^2\zeta^2(1+\zeta^2/3)/5$. By \eqref{eq:splitting},
\begin{align*}
 T(1.18-\zeta^2/4)
 =&\;1.18+\tfrac{89}{3125}\zeta^2-\tfrac{236}{9375}\zeta^4
       -\tfrac{161-25\zeta^2}{6000}\zeta^6\\
 \le&\;1.18+0.03\zeta^2-0.025\zeta^4
 =1.189-0.025(\zeta^2-0.6)^2\\
 <&\;a=T(p).
\end{align*}
Since $T'(q)>0$ for $q>0$, we have $p>1.18-\zeta^2/4$.
For the second estimate,
\[
 \frac{\dd}{\dd p}\big[(\tfrac{74}5-10p)p^{8/3}\big]
 =\tfrac13 p^{5/3}(\tfrac{592}5-110p),\qquad
 \max_{p>0}(\tfrac{74}5-10p)p^{8/3}
 =\tfrac{222}{55}(\tfrac{296}{275})^{8/3}<5 .
\]
By convexity, $(1+\zeta^2/3)^{4/3}\le1+[(4/3)^{4/3}-1]\zeta^2
\le1+\zeta^2/2$. Hence
\[
 C\zeta^{-8/3}=Bp^{8/3}(1+\zeta^2/3)^{4/3}
 \le 5(1+\zeta^2/2).
\]
Since $1-2s=\zeta$, \eqref{eq:LA} yields
\begin{equation}\label{eq:LAest}
 \begin{aligned}
 \frac{L(s)}s=&\;\tfrac35 C\zeta^{-5/3}
 \frac{1-\zeta^{5/3}}{1-\zeta}\le C\zeta^{-5/3},\\
 A(s)=&\;\tfrac3{20}C\zeta^{-5/3}(1-5\zeta/2+3\zeta^{5/3}/2)
 \le\;\tfrac3{20}C\zeta^{-5/3}(1-\zeta)^2(1-\zeta/6).
 \end{aligned}
\end{equation}
The first bound follows from convexity at $1$, and the second from
\[
 (1-\zeta)^2(1-\zeta/6)-(1-5\zeta/2+3\zeta^{5/3}/2)
 =\tfrac16\zeta(1-\zeta^{1/3})^3
 (2+6\zeta^{1/3}+3\zeta^{2/3}+\zeta).
\]

For $I_j=\int_0^1v^j(1-5v^2/7)^{-4/3}\dd v$, use
\[
 3\frac{\dd}{\dd v}\frac{v}{(1-5v^2/7)^{1/3}}
 =(1-5v^2/7)^{-1/3}+2(1-5v^2/7)^{-4/3}.
\]
Integration and $(1-y)^{-1/3}\ge1+y/3+2y^2/9$ for $0\le y<1$ give
\begin{align*}
 2I_0=&\;3(7/2)^{1/3}-\int_0^1(1-5v^2/7)^{-1/3}\dd v\\
 \le&\;3(7/2)^{1/3}-1-5/63-10/441,\qquad
 I_1=\tfrac{21}{10}[(7/2)^{1/3}-1].
\end{align*}
Since $3/2<(7/2)^{1/3}<38/25$,
\[
 I_0<26/15,\qquad
 I_0-I_1\le\tfrac85-\tfrac35(7/2)^{1/3}-\tfrac5{126}-\tfrac5{441}
 <\tfrac{13}{20},\qquad
 \sqrt{2/3}\,(I_0-I_1)<8/15.
\]
Substitution of $v=(1-2t)/\zeta$ in \eqref{eq:Nright} gives
\begin{align*}
 2W=&\;B\zeta I_0,\\
 \mathcal N(w_2)\le&\;
 B\tfrac{\zeta}4
 \big[(1-\zeta)I_0+\sqrt{2/3}\,\zeta(I_0-I_1)\big]
 \le B\tfrac{\zeta(13-9\zeta)}{30}.
\end{align*}
To combine these bounds with \eqref{eq:UV} and \eqref{eq:LAest},
we use three tangent lines at $\zeta=2/3$. The exact remainders are
\begin{align*}
 (1-\zeta)(5+\tfrac52\zeta^2)
 =&\;\tfrac{145}{27}-5\zeta-\tfrac52(\zeta+\tfrac13)(\zeta-\tfrac23)^2,\\
 (1-\zeta)(3+\tfrac52\zeta^2)
 =&\;\tfrac{91}{27}-3\zeta-\tfrac52(\zeta+\tfrac13)(\zeta-\tfrac23)^2,\\
 \tfrac{13-9\zeta}{30}(3+\tfrac52\zeta^2)
 =&\;\tfrac{341}{270}-\tfrac{41}{90}\zeta
   -\tfrac{9\zeta-1}{12}(\zeta-\tfrac23)^2 .
\end{align*}
All three remainders are nonpositive. By
\eqref{eq:Nbound}, \eqref{eq:UV} and \eqref{eq:LAest},
\begin{equation}\label{eq:poly}
 \begin{aligned}
 \frac{\mathcal N(w_1+w_2)^2}{\zeta^2}
 \le&\;\frac{A(s)}{\zeta}\frac{L(s)/s+2W}{\zeta}
       +\left(\frac{\mathcal N(w_2)}{\zeta}\right)^2\\
 \le&\;\tfrac3{20}(1-\tfrac\zeta6)
 (\tfrac{145}{27}-5\zeta)
 \left[\tfrac{145}{27}-5\zeta+\tfrac{26}{15}(\tfrac{91}{27}-3\zeta)\right]
 +(\tfrac{341}{270}-\tfrac{41}{90}\zeta)^2.
 \end{aligned}
\end{equation}
Multiplying the last bound in \eqref{eq:poly} by $\zeta^2$ and
subtracting from $24/25$ gives
\begin{align*}
 \tfrac{24}{25}-\mathcal N(w_1+w_2)^2
 \ge&\;(\zeta-\tfrac23)^2
   \left[\tfrac{54}{25}(1+3\zeta)-\tfrac{59}6\zeta^2+\tfrac{51}{40}\zeta^3\right]\\
 &+\tfrac89\zeta^2(\zeta-\tfrac12)^2
       +\frac{\zeta^2}{437400}(396+5729\zeta+6966\zeta^2)>0 .
\end{align*}
Indeed, the bracket is bounded below by a concave quadratic, and
\[
 \tfrac{54}{25}(1+3\zeta)-10\zeta^2
 \ge\min\left\{\tfrac{54}{25},
  \tfrac{54}{25}(1+3\cdot\tfrac78)-10(\tfrac78)^2\right\}
 =\tfrac{139}{800}\qquad(0\le\zeta\le\tfrac78).
\]

This proves \eqref{eq:necessary} in the remaining range.
\end{proof}

\begin{prop}[Uniqueness at the fission mass]\label{prop:critical}
Up to translation, $B_1$ uniquely minimizes $p(F)+kd(F)$ among
sets $F$ with $|F|=\om$.
\end{prop}
\begin{proof}
Existence follows from Lemma~\ref{lem:range}. For a nonspherical
minimizer, take the weight of Lemma~\ref{lem:chooseweight}.
By subadditivity, \eqref{eq:tinycost} and \eqref{eq:necessary},
\[
 \mathcal N(w)\le\mathcal N(w_0)+\mathcal N(w_1+w_2)
 <\tfrac1{75}+\sqrt{24/25}<1 .
\]
Lemma~\ref{lem:lower} and Proposition~\ref{prop:upper} would then give
\[
 0<R(p)\le\lambda_F\mathcal N(w)\le R(p)\mathcal N(w)<R(p).
\]
This proves the claim.
\end{proof}

\section{Sharpness and the first interval of nonattainment}\label{sec:end}

\begin{proof}[Proof of Theorem~\ref{thm:main}]
By Proposition~\ref{prop:critical}, for every $F$ of volume $\om$
and finite perimeter,
\[
 p+kd\ge1+k
 \quad\Longrightarrow\quad
 D(B_1)-D(F)\le\frac{\om}{6k}\big(P(F)-P(B_1)\big),
\]
with equality only for balls. By \eqref{eq:constants}, $\om/(6k)=C_*$.

For $L>2/a$ consider $F_L=B_{1/a}\cup(Le_1+B_{1/a})$, where $e_1$
is the first coordinate vector. The mean value property applied in
each ball gives
\[
 \iint_{B_{1/a}\times(Le_1+B_{1/a})}\frac{\dd x\dd y}{|x-y|^2}
 =\frac{\om^2}{4L^2}.
\]
Consequently
\begin{equation}\label{eq:twoballs}
 p(F_L)=2a^{-3}=a,\qquad
 d(F_L)=2a^{-6}+\frac{\om^2}{4D(B_1)L^2}=a^{-2}+\frac{3}{8L^2},
\end{equation}
and hence
\[
 \frac{D(B_1)-D(F_L)}{P(F_L)-P(B_1)}
 =C_*-\frac{\om}{16(a-1)L^2}\longrightarrow C_* .
\]
Equality in \eqref{eq:sharp} requires $P(F)=P(B_1)$, so no admissible
quotient attains this limit.
\end{proof}

\begin{proof}[Proof of Theorem~\ref{thm:mass}\textup{(i), (ii)} for $m\le2m_0$]
Every finite-perimeter competitor of volume $m=\om R^4$ has the
form $RF$ with $|F|=\om$. For $m\le\ms$, \eqref{eq:constants} gives
$0<\om R^3/6\le k$. Hence
\[
 \frac{\cE(RF)-\cE(B_R)}{4\om R^3}
 =\left(1-\frac{\om R^3}{6k}\right)(p-1)
  +\frac{\om R^3}{6k}\big[p+kd-(1+k)\big]\ge0.
\]
As the second coefficient is positive, equality forces
$p+kd=1+k$ and hence $F$ is a ball by Proposition~\ref{prop:critical}.

For $\ms<m\le2m_0$ one has $k<\om R^3/6\le a^3/2$.
At the upper endpoint Proposition~\ref{prop:prod} gives
\[
 p+\frac{a^3}2d-\frac{3a}2
 =\frac{a^3}{2p^2}(p^2d-1)+\frac{(p-a)^2(2p+a)}{2p^2}>0 .
\]
Indeed, the two terms can vanish only at $p=1$ and $p=a$,
respectively. At the lower endpoint $p+kd\ge1+k=a+ka^{-2}$.
The affine function
\[
 t\longmapsto p-a+t(d-a^{-2})
\]
is therefore strictly positive on $(k,a^3/2]$. Taking $t=\om R^3/6$
and using \eqref{eq:twoballs} yields
\[
 \cE(RF)>4\om R^3\left(a+\frac{\om R^3}6a^{-2}\right)
 =\lim_{L\to\infty}\cE(RF_L)=2e_{\rm ball}(m/2).
\]
Thus $e(m)=2e_{\rm ball}(m/2)$ and no minimizer exists.
\end{proof}

\section{Comparison with separated balls}\label{sec:compballs}

For $m_i>0$ with $\sum_{i=1}^N m_i=m$, take balls $E_i$ of
volumes $m_i$ with pairwise distances at least $R>0$. Then
\[
 e(m)\le\cE\Big(\bigcup_i E_i\Big)
 =\sum_i e_{\rm ball}(m_i)
   +\sum_{i<j}\iint_{E_i\times E_j}\frac{\dd x\dd y}{|x-y|^2}
 \le\sum_i e_{\rm ball}(m_i)+R^{-2}\sum_{i<j}m_i m_j .
\]
Letting $R\to\infty$ gives
\begin{equation}\label{eq:subadd}
 e(m)\le\sum_{i=1}^N e_{\rm ball}(m_i).
\end{equation}

For $m>2m_0$ we measure lengths in units of the optimal radius
$R_0$ of Lemma~\ref{lem:scaling}. For $|R_0\Omega|=m$ we use
\begin{equation}\label{eq:secondunits}
 r=\frac{m}{m_0}=\frac{|\Omega|}{\om},\qquad
 \xi=\frac{P(\Omega)}{4r\om},\qquad y=\frac{D(\Omega)}{rD(B_1)}.
\end{equation}

\begin{lem}\label{lem:separated-balls}
If $R_0\Omega$ minimizes $\cE$ at mass $m>2m_0$, then on
$\partial\Omega$ we have
\begin{equation}\label{eq:EL2}
 H+3U=3\Lambda,\qquad \Lambda=\xi+y,\qquad U=\frac{v_\Omega}{\om}.
\end{equation}
Moreover, with $f(x)=2x^{-1/4}+x^{1/2}-3$ for $x>0$,
\begin{equation}\label{eq:eta2}
 0\le\frac{(\xi-1)^2(2\xi+1)}{\xi^2}
 \le 2\xi+y-3\le\eta(r):=\min_{i=1,2,\ldots} f(r/i).
\end{equation}
In particular, $r$ cannot be an integer.
\end{lem}
\begin{proof}
Since $R_0^3=3/\om$, the rescaled energy is
\[
 \frac{\cE(R_0\Omega)}{R_0^3}
 =P(\Omega)+\frac3\om D(\Omega)=2r\om(2\xi+y).
\]
Applying \eqref{eq:pressure} with $\sigma=3/\om$ gives
\[
 H+3U=\frac{3P(\Omega)+18D(\Omega)/\om}{4r\om}=3(\xi+y),
\]
which proves \eqref{eq:EL2}. Proposition~\ref{prop:prod} gives
$\xi^2y\ge1$, so
\[
 2\xi+y-3\ge 2\xi+\xi^{-2}-3
 =\frac{(\xi-1)^2(2\xi+1)}{\xi^2}.
\]
Taking $N=i$ and $m_1=\cdots=m_i=m/i$ in \eqref{eq:subadd} gives
\[
 2\xi+y\le
 \frac{4i\om(r/i)^{3/4}+2i\om(r/i)^{3/2}}{2r\om}
 =2(r/i)^{-1/4}+(r/i)^{1/2}=3+f(r/i).
\]
The minimum in \eqref{eq:eta2} exists since $f(r/i)\to\infty$ as
$i\to\infty$. If $r$ were an integer, $i=r$ would force $\xi=y=1$.
Equality in Proposition~\ref{prop:prod} would then make $\Omega$
a ball, for which $\xi=r^{-1/4}<1$.
\end{proof}

Between consecutive integers we can control $r\eta(r)$ by comparing
with just the two corresponding numbers of balls.

\begin{lem}\label{lem:mass-intervals}
Let $j\ge2$ be an integer and $j<r<j+1$. Then
\begin{equation}\label{eq:logf}
 \begin{aligned}
 rf(r/j)\le&\;\tfrac{11}2(r-j)f(11/9)
 <\frac{11}{2\cdot128}(r-j)
 &&(j<r\le j+4/9),\\
 rf(r/(j+1))\le&\;\tfrac{22}5(j+1-r)f(22/27)
 <\frac{22}{5\cdot128}(j+1-r)
 &&(j+4/9\le r<j+1).
 \end{aligned}
\end{equation}
Take $i=j$ in the first range and $i=j+1$ in the second, with
either choice at $r=j+4/9$. Then
\begin{equation}\label{eq:transitionbounds}
 0<\eta(r)\le f(r/i)<\tfrac1{128},\qquad
 r\eta(r)\le rf(r/i)<\tfrac1{52},\qquad
 (j+\tfrac49)^{-1/2}\le\sqrt{9/22}<\tfrac{16}{25}.
\end{equation}
\end{lem}
\begin{proof}
We have
\[
 f(x)=\frac{(x^{1/4}-1)^2(x^{1/4}+2)}{x^{1/4}},\qquad
 f'(x)=\frac{x^{3/4}-1}{2x^{5/4}} .
\]
Thus $f$ vanishes only at $1$ and the minimum in \eqref{eq:eta2}
is positive for noninteger $r$. The choice of $i$ and $j\ge2$ give
\[
 (\tfrac{19}{20})^4<\tfrac{22}{27}\le\frac ri\le\tfrac{11}9
 <(\tfrac{61}{58})^4.
\]
By monotonicity on either side of $1$,
\[
 f(r/i)\le\max\{f(22/27),f(11/9)\}
 <\max\left\{\frac{59}{19\cdot20^2},
             \frac{9\cdot177}{61\cdot58^2}\right\}<\tfrac1{128}.
\]
On $[22/27,11/9]$ we have
\[
 (xf(x))''=\tfrac38x^{-5/4}(2x^{3/4}-1)>0.
\]
For $g(x)=xf(x)$ the two secant slopes from $1$ are
\[
 \frac{g(11/9)}{11/9-1}=\tfrac{11}2 f(11/9),\qquad
 \frac{g(22/27)}{22/27-1}=-\tfrac{22}5 f(22/27).
\]
Apply convexity at $x=r/i$ and multiply by $i$ to obtain
\eqref{eq:logf}. The two linear bounds
on the right agree at $j+4/9$, where their common value is
\[
 \frac{11}{2\cdot128}\frac49
 =\frac{22}{5\cdot128}\frac59=\frac{22}{9\cdot128}<\frac1{52}.
\]
This proves \eqref{eq:transitionbounds} since $j+4/9\ge22/9$.
\end{proof}

\section{Exterior moments and diameter estimates}\label{sec:exterior}

Let $\Omega$ be a bounded connected $C^{3,\beta}$ domain as in
Lemma~\ref{lem:capacity}. We retain $K,U_\infty,u,g,\psi,\mu,\lambda$
and $C=\mu(\partial K)$ from that lemma. For each regular value
$t\in(0,1)$ let $\Gamma_t=\{u=t\}$, with normal $\nu=-\nabla u/g$,
and let $\Gamma_1=\partial K$. On $\Gamma_t$ we use $q_t=g/(2t)$.
For $0\le t\le1$ define
\[
 a(t)=\int_{\{0<u<t\}}u\dd\lambda,\qquad
 \mathcal A=\int_{\partial K}(H-\tfrac32g)\dd\mu,\qquad
 \mathcal B=\int_{\partial K}g\dd\mu .
\]

\begin{lem}[Flux through the level sets]\label{lem:levels}
The measure $\lambda$ is finite, with
\begin{equation}\label{eq:total-lambda}
 a(1)=\mathcal A\ge0,\qquad
 J:=\lambda(U_\infty)=\mathcal A+\mathcal B-2\sqrt C .
\end{equation}
For every regular $t\in(0,1)$ and for $t=1$,
\begin{align}
 \frac1{4\pi^2 t^{3/2}}\int_{\Gamma_t}g^2\dd S
 =&\;2\sqrt C+\int_{U_\infty}(1-u/t)_+\dd\lambda
 \le\mathcal B,\label{eq:level-bound}\\
 a(t)=&\;\frac{\sqrt t}{4\pi^2}\int_{\Gamma_t}g(H-3q_t)\dd S .
 \label{eq:level-first}
\end{align}
The normalized flux in \eqref{eq:level-bound} extends to a
nondecreasing function of $t$ on $(0,1]$.
The function $a$ is absolutely continuous and nondecreasing on $[0,1]$.
At every regular $t\in(0,1)$,
\begin{equation}\label{eq:derivative-a}
 4\pi^2 a'(t)=\sqrt t\int_{\Gamma_t}
 \left(|A-q_t\id|^2+|\nabla_{\Gamma_t}\log q_t|^2\right)\dd S .
\end{equation}
\end{lem}
\begin{proof}
For $D_{t,R}=B_R\cap\{u<t\}$ and $R$ large,
$g>0$ near $\partial D_{t,R}$ by regularity of the level, the
Hopf lemma at $t=1$ and \eqref{eq:farfield}. On $\Gamma_t$ the
outer normal to $D_{t,R}$ is $n=-\nu$. By \eqref{eq:level-hessian},
\[
 \partial_n u=g,\qquad
 \partial_n\psi=\frac{g}{\sqrt t}(H-q_t).
\]
On $\partial B_R$, \eqref{eq:farfield} gives
\[
 \int_{\partial B_R}\partial_R\psi\dd S
 =-8\pi^2\sqrt C+O(R^{-1}),\qquad
 \int_{\partial B_R}(u\partial_R\psi-\psi\partial_Ru)\dd S=O(R^{-2}).
\]
Taking $F=1$ and $F=u$ in \eqref{eq:weak-green} and letting
$R\to\infty$ gives, respectively,
\begin{equation}\label{eq:level-flux}
 \lambda(\{0<u<t\})+2\sqrt C
 =\frac{1}{4\pi^2\sqrt t}\int_{\Gamma_t}g(H-q_t)\dd S
\end{equation}
and \eqref{eq:level-first}. At $t=1$ these identities give
\eqref{eq:total-lambda}. Subtracting \eqref{eq:level-first}
divided by $t$ from \eqref{eq:level-flux} yields the identity in
\eqref{eq:level-bound}. The bound follows from
$(1-u/t)_+\le 1-u$ and equality at $t=1$.

Positivity and dominated convergence give a continuous nondecreasing
extension in \eqref{eq:level-bound}.

We verify that $\lambda$ gives no mass to $\mathcal Z=\{g=0\}\cap U_\infty$.
Analyticity and nonconstancy give $\mathcal Z=\bigcup_{m\ge2}\mathcal Z_m$,
where
\[
 \mathcal Z_m=\{x\in U_\infty:D^iu(x)=0\ (1\le i<m),\ D^mu(x)\ne0\}.
\]
At each $x\in\mathcal Z_m$ some $v=\partial^\alpha u$, $|\alpha|=m-2$,
has $D^2v(x)\ne0$. This matrix is symmetric and trace free, so
two components of $\nabla v$ have independent gradients at $x$.
Both vanish on $\mathcal Z_m$. The implicit function theorem and
a countable subcover give $\HH^3(\mathcal Z_m)=0$.
On compact subsets of $U_\infty$, $\psi$ is locally Lipschitz.
For a cutoff $\mathbf1_{B_r}\le\chi\le\mathbf1_{B_{2r}}$,
$|\nabla\chi|\le c/r$, we have locally uniformly
\[
 4\pi^2\lambda(B_r)\le-\int\nabla\psi\cdot\nabla\chi\dd x
 \le c' r^3 .
\]
Since $\HH^3(\mathcal Z)=0$, a covering by balls gives
$\lambda(\mathcal Z)=0$. Each level is therefore $\lambda$-null,
as its regular part is locally a hypersurface. By
\eqref{eq:regular-density} and coarea on $\{g>0\}$,
\[
 4\pi^2[a(t)-a(s)]=\int_s^t\sqrt v\int_{\Gamma_v}
 \left(|A-q_v\id|^2+|\nabla_{\Gamma_v}\log q_v|^2\right)\dd S\dd v,
 \qquad 0\le s<t\le1 .
\]
Sard's theorem allows us to integrate over regular values only.
This proves absolute continuity. Near any regular $t\in(0,1)$
the flow of $\nabla u/g^2$ identifies the levels in a compact band,
so the integrand is continuous and \eqref{eq:derivative-a} follows.
\end{proof}

\begin{prop}[Exterior moment identity]\label{prop:exterior-moment}
Choose the origin at the barycenter of $\mu$ and let $S$ be its
normalized second moment, so that
\[
 \int_{\partial K} y\dd\mu(y)=0,\qquad
 S=\frac1C\int_{\partial K}|y|^2\dd\mu(y).
\]
Then both integrals on the left are finite and
\begin{equation}\label{eq:exteriormoment}
 \begin{aligned}
 & \int_{U_\infty}|x|^2\dd\lambda
 +\frac{\sqrt C}{2\pi^2}\int_{U_\infty}
       \left(\frac gu-2\sqrt{\frac uC}\right)^2\dd x\\
 =&\;\int_{\partial K}\big[|x|^2(H-g/2)+2x\cdot\nu\big]\dd\mu
    -2 C^{3/2}-\sqrt C S-\frac{2|K|}{\pi^2\sqrt C}.
 \end{aligned}
\end{equation}
The integral of the square vanishes precisely when $\mathcal A=0$.
Each condition is equivalent to $K$ being a closed ball.
\end{prop}

\begin{proof}
Put $\phi=\psi-u/\sqrt C$ and
\[
 Z=|x|^2\nabla\phi-2x\phi-2\sqrt C\,\nabla\log u.
\]
Since $\Delta\phi=4\pi^2\lambda$ and $\Delta\log u=-g^2/u^2$,
in distributions we have
\begin{align*}
 \diver Z=&\;4\pi^2|x|^2\dd\lambda+
 \left(2\sqrt C\frac{g^2}{u^2}-8\frac g{\sqrt u}
                          +\frac{8u}{\sqrt C}\right)\dd x\\
 =&\;4\pi^2|x|^2\dd\lambda+
 2\sqrt C\left(\frac gu-2\sqrt{\frac uC}\right)^2\dd x .
\end{align*}
For $D_{1,R}=B_R\setminus K$, apply \eqref{eq:weak-green} with
$F=|x|^2$ and the classical divergence theorem to the terms containing
$u$ and $\log u$. This gives the identity
\begin{equation}\label{eq:momentflux}
 \begin{aligned}
&4\pi^2\int_{D_{1,R}}|x|^2\dd\lambda
  +2\sqrt C\int_{D_{1,R}}\left(\frac gu-2\sqrt{\frac uC}\right)^2\dd x\\
 =&\;\int_{\partial K}Z\cdot(-\nu)\dd S
          +\int_{\partial B_R}Z\cdot\theta\dd S ,
 \end{aligned}
\end{equation}
where $\theta=x/R$ on $\partial B_R$.
On $\partial K$, $\partial_{-\nu}u=\partial_{-\nu}\log u=g$ and
$\partial_{-\nu}\psi=g(H-g/2)$. Consequently
\begin{align*}
 Z\cdot(-\nu)=&\;g\big[|x|^2(H-g/2)+2x\cdot\nu\big]
 -\frac{|x|^2g+2x\cdot\nu}{\sqrt C}-2\sqrt C\,g,\\
 \int_{\partial K}|x|^2g\dd S=&\;4\pi^2CS,\qquad
 \int_{\partial K}x\cdot\nu\dd S=4|K|.
\end{align*}

For the outer flux, expand \eqref{eq:layer} at $x=R\theta$.
Since $\int y\dd\mu=0$ and the support is compact,
\begin{align*}
 \frac{R^2}{|R\theta-y|^2}
 =&\;1+\frac{2\theta\cdot y}R
       +\frac{4(\theta\cdot y)^2-|y|^2}{R^2}+O(R^{-3}),\\
 Q(\theta)=&\;\frac4C\int(\theta\cdot y)^2\dd\mu(y)-S,\qquad
 \int_{\mathbb S^3}Q\dd S=0 .
\end{align*}
The last equality uses the spherical average $|y|^2/4$ of
$(\theta\cdot y)^2$. The rescaled kernel is smooth in
$(R^{-1},\theta)$ near $R^{-1}=0$, uniformly on $\operatorname{spt}\mu$.
The expansions may therefore be differentiated termwise. We get
\begin{align*}
 u=&\;CR^{-2}\big(1+Q/R^2+O(R^{-3})\big),\\
 g=&\;\sqrt{(\partial_Ru)^2+R^{-2}|\nabla_{\mathbb S^3}u|^2}
    =2CR^{-3}\big(1+2Q/R^2+O(R^{-3})\big),\\
 \phi=&\;\sqrt C R^{-2}\big(1+2Q/R^2+O(R^{-3})\big),\\
 \partial_R\log u=&\;-2/R-2Q/R^3+O(R^{-4}),\\
 Z\cdot\theta
 =&\;R^2\partial_R\phi-2R\phi-2\sqrt C\,\partial_R\log u
 =-8\sqrt C\,Q/R^3+O(R^{-4}).
\end{align*}
Thus $\int_{\partial B_R}Z\cdot\theta\dd S=O(R^{-1})$.
Both integrals on the left of \eqref{eq:momentflux} increase with
$R$, and their sum has a finite limit. Monotone convergence and
division by $4\pi^2$ give \eqref{eq:exteriormoment}.

If the square integrates to zero, continuity gives
$g=2u^{3/2}/\sqrt C$, so $\psi=2u/\sqrt C$ is harmonic.
Hence $\lambda=0$ and $K$ is a ball by Lemma~\ref{lem:capacity}.
Conversely, $\mathcal A=0$ implies that $K$ is a ball by the same
lemma. In that case $u=C/|x|^2$ in the centered coordinates and
$g=2u^{3/2}/\sqrt C$, so the square vanishes.
\end{proof}

\begin{cor}\label{cor:charge}
If $\mathcal A>0$, then
\begin{equation}\label{eq:jensencharge}
 \frac{C J^2}{\mathcal A}\le C\int_{U_\infty}\frac{\dd\lambda}{u}
 \le J S+\int_{U_\infty}|x|^2\dd\lambda .
\end{equation}
\end{cor}
\begin{proof}
Jensen's inequality for the centered probability $\mu/C$ gives,
for $x\in U_\infty$,
\[
 u(x)=\int |x-y|^{-2}\dd\mu(y)\ge
 \frac{C^2}{\int |x-y|^2\dd\mu(y)}=\frac{C}{|x|^2+S}.
\]
Hence, by Cauchy--Schwarz and \eqref{eq:total-lambda},
\[
 J^2\le\int u\dd\lambda\int u^{-1}\dd\lambda
 \le\frac{\mathcal A}C
 \left(JS+\int|x|^2\dd\lambda\right)<\infty
\]
by Proposition~\ref{prop:exterior-moment}.
\end{proof}

To estimate the diameter of $\Omega$, we first bound the width of
a smooth domain in terms of the curvature of its boundary. The
boundary and its hyperplane sections may be disconnected.

\begin{lem}[Directional diameter estimate]\label{lem:directional}
Let $G\subset\R^4$ be a bounded connected smooth domain and
$\Gamma=\partial G$. For $\theta=H/3$,
\begin{equation}\label{eq:directional}
 4\pi\operatorname{diam}G\le\int_\Gamma
 \left(\tfrac{25}{16}\theta^2+\tfrac32|A-\theta\id|^2\right)\dd S .
\end{equation}
\end{lem}
\begin{proof}
Choose $x_\pm\in\overline G$ with
$x_+-x_-=Ld$, $L=\operatorname{diam}G$, $|d|=1$. For $e\in\mathbb S^3$,
connectedness gives an interval of heights of length
\[
 \sup_{x\in G}x\cdot e-\inf_{x\in G}x\cdot e
 \ge|(x_+-x_-)\cdot e|=L|d\cdot e|.
\]
At every regular height $h$ in this interval the bounded section
has nonempty smooth boundary $\Sigma_h=\Gamma\cap\{x\cdot e=h\}$.
For $v=|e^\top|>0$ and $\xi=e^\top/v$, its outer normal and mean
curvature in the slicing plane satisfy
\[
 n_h=\frac{\nu-(\nu\cdot e)e}{v},\qquad
 \langle D_Xn_h,Y\rangle=\frac{\langle AX,Y\rangle}{v}
 \quad(X,Y\in T\Sigma_h),\qquad H_h=\frac{H-A(\xi,\xi)}{v}.
\]
For $\zeta\in e^\perp$ of unit length, maximize $x\cdot\zeta$
on the closure of the section. At a maximum, every curve
$\sigma\subset\Sigma_h$ with $\sigma'(0)=X$ through that point satisfies
\[
 n_h=\zeta,\qquad
 \langle D_Xn_h,X\rangle=-\sigma''(0)\cdot\zeta\ge0 .
\]
Thus the Gauss map restricted to points of nonnegative principal
curvatures covers $\mathbb S^2$. By the area formula,
\[
 4\pi\le\int_{\Sigma_h}(\kappa_1\kappa_2)_+\dd\HH^2
 \le\tfrac14\int_{\Sigma_h}H_h^2\dd\HH^2 .
\]
Setting the inner integral to zero at critical heights, we obtain
by Sard's theorem and coarea on $\{v>0\}$
\begin{equation}\label{eq:slice-width}
 4\pi L|e\cdot d|\le
 \tfrac14\int_{\mathbb R}\int_{\Sigma_h}H_h^2\dd\HH^2\dd h
 =\int_{\Gamma\cap\{v>0\}}\frac{(H-A(\xi,\xi))^2}{4v}\dd S .
\end{equation}
In the angular integrals below the quotients involving $v$
are extended by zero at $v=0$. For fixed $x\in\Gamma$ this excludes
only $e=\pm\nu(x)$ from the calculation.

We average \eqref{eq:slice-width} over the slicing direction.
For uniform $e\in\mathbb S^3$ the density of $s=e\cdot d$ is
$(2/\pi)\sqrt{1-s^2}$. Use the weight
\[
 m(s)=\frac{81\pi}{68}\frac{\dd}{\dd s}\frac{s}{(9-8s^2)^{5/2}}
     =\frac{81\pi}{68}\frac{9+32s^2}{(9-8s^2)^{7/2}} .
\]
Substituting $s=3r/\sqrt{1+8r^2}$ gives
\begin{align*}
 \EE_e[m(e\cdot d)|e\cdot d|]
 =&\;\frac4\pi\int_0^1 s\sqrt{1-s^2}\,m(s)\dd s\\
 =&\;\frac3{17}\int_0^1 r\sqrt{1-r^2}(1+40r^2)\dd r
 =\frac3{17}\left(\tfrac13+\tfrac{80}{15}\right)=1 .
\end{align*}
Choose $(e,\zeta)$ uniformly among ordered orthonormal pairs.
Conditionally on either vector the other is uniform on its orthogonal
two-sphere, whose coordinate density is $1/2$ on $[-1,1]$. Thus for $p\in\R^4$,
\begin{align*}
 \EE[|p\cdot\zeta|\mid e]=&\;\tfrac12\sqrt{|p|^2-(p\cdot e)^2},\\
 \EE[m(e\cdot d)\mid\zeta]=&\;\int_0^1
 m\left(r\sqrt{1-(\zeta\cdot d)^2}\right)\dd r
 =\frac{81\pi}{68[1+8(\zeta\cdot d)^2]^{5/2}} .
\end{align*}
Integrate in polar coordinates and then use $x=w-\tfrac23(w\cdot d)d$,
with Jacobian $1/3$. Since $\EE_\zeta|\zeta\cdot d|=4/(3\pi)$,
\begin{align*}
 \EE_\zeta\frac{|p\cdot\zeta|}{[1+8(\zeta\cdot d)^2]^{5/2}}
 =&\;\frac5{2\pi^2}\int_{|x|^2+8(x\cdot d)^2<1}|p\cdot x|\dd x\\
 =&\;\tfrac13\EE_\zeta\big|(p-\tfrac23(p\cdot d)d)\cdot\zeta\big|
 =\frac4{27\pi}\sqrt{9|p|^2-8(p\cdot d)^2}.
\end{align*}
Taking the two conditional expectations in turn,
\begin{equation}\label{eq:angular-coeff}
 \begin{aligned}
 \EE_e\left[m(e\cdot d)\sqrt{|p|^2-(p\cdot e)^2}\right]
 =&\;2\EE[m(e\cdot d)|p\cdot\zeta|]
 =\;\tfrac6{17}\sqrt{9|p|^2-8(p\cdot d)^2}.
 \end{aligned}
\end{equation}

Decompose $d=z\nu+\sqrt{1-z^2}\,u$ with $u$ a unit tangent vector,
arbitrary at $|z|=1$. Put $y=\sqrt{9-8z^2}\in[1,3]$.
For $X\in T\Gamma$ and $v>0$, differentiation at $p=\nu$ gives
\[
 \left.\frac{\dd^2}{\dd t^2}\sqrt{|\nu+tX|^2-[(\nu+tX)\cdot e]^2}\right|_{t=0}
 =\frac{|X|^2-(X\cdot e)^2}{v}
   -\frac{(\nu\cdot e)^2(X\cdot e)^2}{v^3}
 =\frac{|X|^2-(X\cdot\xi)^2}{v}.
\]
For $e=\pm\nu$ the square root equals $|t|\,|X|$. These two
directions are null for the angular measure. For $v>0$ let $a,b$
be the projections of $\nu,X$ onto $e^\perp$, so $|a|=v$.
Convexity of the norm and concavity of the square root give, for $t\ne0$,
\begin{align*}
 0\le\frac{|a+tb|+|a-tb|-2v}{t^2}
 \le&\;\frac{|a+tb|^2+|a-tb|^2-2v^2}{2vt^2}
 =\;\frac{|b|^2}{v}\le\frac{|X|^2}{v}.
\end{align*}
Since $m$ is bounded and $\EE_e[v^{-1}]=(2/\pi)\int_{-1}^1\dd s=4/\pi$,
dominated convergence applies to the symmetric second difference
of \eqref{eq:angular-coeff}.
On the right, $8(1-z^2)=y^2-1$ gives the second derivative
\[
 \frac6{17}\left[\frac{9|X|^2-8(d\cdot X)^2}{y}
 -\frac{64z^2(d\cdot X)^2}{y^3}\right]
 =\frac{54}{17y}|X|^2-\frac{54(y^2-1)}{17y^3}(u\cdot X)^2 .
\]
Equating the Hessians on $T\Gamma$ yields
\[
 \EE_e\left[m(e\cdot d)\frac{\id-\xi\otimes\xi}{v}\right]
 =\frac{54}{17y}\id-\frac{54(y^2-1)}{17y^3}u\otimes u .
\]
Taking the trace and contracting with $C=A-\theta\id$ gives, for $c=C(u,u)$,
\[
 \EE_e\frac{m(e\cdot d)}v=\frac{27(1+2y^2)}{17y^3},\qquad
 \EE_e\frac{m(e\cdot d)C(\xi,\xi)}v=\frac{54(y^2-1)}{17y^3}c .
\]
Since $C(\xi,\xi)^2=\langle C,\xi\otimes\xi-\id/3\rangle^2\le2|C|^2/3$,
averaging \eqref{eq:slice-width} by Tonelli's theorem gives
\begin{equation}\label{eq:angular-average}
 \begin{aligned}
 4\pi L\le&\;\int_\Gamma\EE_e\left[
    m(e\cdot d)\frac{(\theta-C(\xi,\xi)/2)^2}{v}\right]\dd S\\
 \le&\;\int_\Gamma\frac{27}{17y^3}
 \left[(1+2y^2)(\theta^2+|C|^2/6)-2(y^2-1)\theta c\right]\dd S .
 \end{aligned}
\end{equation}

To estimate the mixed term, we use a tangential divergence.
By Codazzi, $\diver_\Gamma(H\id-A)=0$. Since
$\nabla_\Gamma z=A d^\top$, $\nabla_\Gamma d^\top=-zA$ and
$A(H\id-A)=2\theta^2\id+\theta C-C^2$,
\begin{align*}
 f(z)=&\;-\frac{28z}{51y},\qquad
 f'(z)=-\frac{84}{17y^3},\\
 \diver_\Gamma\big(f(z)(H\id-A)d^\top\big)
 =&\;(1-z^2)f'(z)(2\theta^2+\theta c-|Cu|^2)
       -zf(z)(6\theta^2-|C|^2)\\
 =&\;-\frac{21(y^2-1)}{34y^3}(2\theta^2+\theta c-|Cu|^2)
       +\frac{7(9-y^2)}{102y}(6\theta^2-|C|^2).
\end{align*}
Subtract the last integrand of \eqref{eq:angular-average} from
that of \eqref{eq:directional} and add this divergence. The result is
\begin{align*}
 \mathcal D=&\;\left(\frac{25}{16}-\frac{6+12y^2+7y^4}{17y^3}\right)\theta^2
 +\frac{87(y^2-1)}{34y^3}\theta c\\
 &+\left(\frac32-\frac{27+117y^2-7y^4}{102y^3}\right)|C|^2
 +\frac{21(y^2-1)}{34y^3}|Cu|^2 .
\end{align*}
The coefficient of $|C|^2$ equals $8/51$ at $y=1$ and has derivative
$(81y^{-4}+117y^{-2}+7)/102>0$. Since
\[
 |C|^2\ge\tfrac32c^2,\qquad |Cu|^2\ge c^2,\qquad
 \theta c+\frac{3\theta^2}{10y}+\frac{5y c^2}{6}
 =\frac{(3\theta+5yc)^2}{30y},
\]
we obtain
\[
 \mathcal D\ge\frac{P_1(y)}{1360y^4}\,\theta^2+\frac{P_2(y)}{68y^3}\,c^2 ,
\]
where, setting $h=y-1\in[0,2]$, we have
\begin{align*}
 P_1(y)=&\;2125y^4-560y^5-960y^3-1044y^2-480y+1044\\
 =&\;125+104h+(3-y)h\big[74+1650h+(1235+560y)h^2\big]>0,\\
 P_2(y)=&\;7y^4+8y^3-75y^2+145y-69\\
 =&\;16+h(56-9y)+h^3(29+7y)>0 .
\end{align*}
Integrating over $\Gamma$ proves \eqref{eq:directional}, since
$\int_\Gamma\diver_\Gamma(f(z)(H\id-A)d^\top)\dd S=0$.
\end{proof}

\begin{cor}\label{cor:diam}
With $L=\operatorname{diam}\Omega$ we have
\begin{equation}\label{eq:diambound}
 L\le\tfrac75\mathcal B+15\mathcal A .
\end{equation}
\end{cor}
\begin{proof}
For regular $t\in(0,1)$ the connected set $K$ lies in one component
of $\{u>t\}$. Any other component would have compact closure in
$U_\infty$ and boundary data $u=t$, contrary to the maximum principle.
Apply \eqref{eq:directional} to $\{u>t\}$, whose diameter is at least $L$.
By orthogonality of the trace and trace-free parts,
\begin{align*}
 \tfrac{25}{16}\theta^2+\tfrac32|A-\theta\id|^2
 =&\;\tfrac{25}{16}\big[q_t^2+2q_t(\theta-q_t)\big]
 +\tfrac32|A-q_t\id|^2-\tfrac{47}{16}(\theta-q_t)^2 .
\end{align*}
By \eqref{eq:level-bound}--\eqref{eq:derivative-a} in Lemma~\ref{lem:levels},
\begin{align*}
 \int_{\Gamma_t}q_t^2\dd S
 =&\;\frac1{4t^2}\int_{\Gamma_t}g^2\dd S\le \pi^2t^{-1/2}\mathcal B,\\
 \int_{\Gamma_t}q_t(\theta-q_t)\dd S
 =&\;\frac1{6t}\int_{\Gamma_t}g(H-3q_t)\dd S
   =\tfrac{2\pi^2}3t^{-3/2}a(t),\\
 \sqrt t\int_{\Gamma_t}|A-q_t\id|^2\dd S
 \le&\;4\pi^2a'(t),\\
 4\pi L\sqrt t\le&\;\pi^2\left[\tfrac{25}{16}\mathcal B
                    +\tfrac{25}{12t}a(t)+6a'(t)\right].
\end{align*}
Since $a$ is absolutely continuous and $0\le a(t)\le\mathcal A$,
integration over $((3/4)^2,1)$ gives
\[
 \tfrac83\big[1-(3/4)^3\big]L
 \le\pi\left\{\tfrac{25}{16}\big[1-(3/4)^2\big]\mathcal B
       +\left[6+\tfrac{25}6\log(4/3)\right]\mathcal A\right\}.
\]
Convexity of $1/x$ gives $\log(4/3)\le(1+3/4)/6=7/24$.
Using $\pi<22/7$ yields
\[
 L\le\tfrac{825}{592}\mathcal B+\tfrac{11429}{777}\mathcal A
 \le\tfrac75\mathcal B+15\mathcal A .\qedhere
\]
\end{proof}

\section{A necessary inequality for a supercritical minimizer}\label{sec:necessary}

Suppose $R_0\Omega$ attains $e(m)$ for $m>2m_0$ and use
\eqref{eq:secondunits}. By Lemma~\ref{lem:separated-balls},
$j<r<j+1$ for some integer $j\ge2$. Take the representative of
Lemma~\ref{lem:regularity} and center $\mu$ as in
Proposition~\ref{prop:exterior-moment}. Set
\begin{equation}\label{eq:dimensionless}
 b=\frac Cr,\qquad z=\frac{\mathcal B}{2C},\qquad
 \rho=\frac{\mathcal A}{3C},\qquad \eta_r=\eta(r).
\end{equation}
Write $\av{\cdot}$ and $\EE_\mu$ for averages against
$\dd S/P(\Omega)$ on $\partial\Omega$ and $\mu/C$, respectively.
Set $\gamma=g/2$ on $\partial K$ and $\gamma=0$ elsewhere on
$\partial\Omega$.

\begin{lem}[Energy and boundary flux]\label{lem:budget}
Let $d=\xi-b/z$, $s=\log(z\sqrt b)$, $t=\log(b/z)$ and
$w=1/(z\sqrt C)$. Then $d\ge0$, $\rho>0$ and
\begin{align}
 \rho+d+\frac bz+z+\frac1b=&\;2\xi+y\le3+\eta_r,\label{eq:budget}\\
 \rho+d+\frac{24}{25}
 \left(\frac{s^2}3+\frac{2t^2}3+\frac{(s+t)^2}9\right)
 \le&\;\eta_r.\label{eq:loss}
\end{align}
Moreover,
\begin{equation}\label{eq:logs}
 \tfrac9{10}<b,z,b/z<\tfrac{10}9,\qquad
 0<w=\frac{e^{-s}}{\sqrt r}<\tfrac56,\qquad
 J=Cz(2-2w+3\rho/z)>0 .
\end{equation}
\end{lem}
\begin{proof}
By \eqref{eq:secondunits}, \eqref{eq:layer} and \eqref{eq:dimensionless},
\begin{equation}\label{eq:chargeav}
 \dd\mu=\frac{\gamma}{2\pi^2}\dd S,\qquad
 \xi\av\gamma=b,\qquad
 \EE_\mu F=\frac{\av{\gamma F}}{\av\gamma},\qquad
 \EE_\mu\gamma=\frac{\xi\av{\gamma^2}}b=z .
\end{equation}
In particular,
\begin{equation}\label{eq:two-variances}
 \frac{\av{(\gamma-\av\gamma)^2}}{\av\gamma^2}
 =\frac{z\xi}{b}-1=\frac{zd}b\ge0,\qquad
 \xi\av{(\gamma-z)^2}=\xi z^2-bz=z^2d .
\end{equation}
Averaging \eqref{eq:EL2} and using \eqref{eq:layer} gives
\[
 \EE_\mu U=\frac{|\Omega|}{\om C}=\frac1b,\qquad
 \xi+y=\tfrac13\EE_\mu H+\EE_\mu U=\rho+z+\frac1b.
\]
Adding $\xi=d+b/z$ and applying \eqref{eq:eta2} proves \eqref{eq:budget}.

By \eqref{eq:total-lambda}, $\rho\ge0$. The factors $z,1/b,b/z$
have product one, so each of them satisfies, by \eqref{eq:budget}
and \eqref{eq:transitionbounds},
\[
 x+\frac2{\sqrt x}\le3+\eta_r<\frac{385}{128}
 <\min\left\{\frac9{10}+2\sqrt{\frac{10}9},
             \frac{10}9+2\sqrt{\frac9{10}}\right\}.
\]
Since $(x+2/\sqrt x)'=1-x^{-3/2}$, these factors and their reciprocals
lie in $(9/10,10/9)$. Thus $|\log x|<\log(10/9)<1/9<3/25$.
Taylor's formula for the exponential gives
\[
 x\ge1+\log x+\left(\tfrac12+\tfrac16\log x\right)(\log x)^2
 \ge1+\log x+\tfrac{12}{25}(\log x)^2.
\]
With $\log z=(2s-t)/3$ and $\log b=2(s+t)/3$, summation yields
\begin{align*}
 z+1/b+b/z-3
 \ge&\;\tfrac{12}{25}\big[(\log z)^2+(\log b)^2+t^2\big]\\
 =&\;\tfrac{24}{25}\left(\tfrac{s^2}3+\tfrac{2t^2}3+\tfrac{(s+t)^2}9\right).
\end{align*}
This proves \eqref{eq:loss} by \eqref{eq:budget}. Finally,
$e^{|s|}<(10/9)^{3/2}$ and \eqref{eq:total-lambda} give
\[
 w<\frac{(10/9)^{3/2}}{\sqrt2}<\frac56,\qquad
 J=3C\rho+2Cz-2\sqrt C=Cz(2-2w+3\rho/z)>0 .
\]
Hence $3C\rho=\int_{U_\infty}u\dd\lambda>0$ since $u>0$.
\end{proof}

To control the boundary term in \eqref{eq:exteriormoment}, we
estimate the variance of $H-\gamma$. We use the parameters
\begin{equation}\label{eq:smallparameters}
 \tau=\sqrt{d/\eta_r}\in[0,1),\qquad
 0<h=\rho/z\le\tfrac{10}9\eta_r<\tfrac1{100}
\end{equation}
from \eqref{eq:transitionbounds}, \eqref{eq:loss} and \eqref{eq:logs}.

\begin{lem}[Boundary variance]\label{lem:boundary-variance}
Under the probability law $\mu/C$ we have
\begin{equation}\label{eq:varW}
 W^2:=\frac{\operatorname{Var}_\mu(H-\gamma)}{z^2}
 \le\frac{2}{15}(1+10\tau),\qquad W\ge0 .
\end{equation}
\end{lem}
\begin{proof}
Taking the covariance of \eqref{eq:EL2} with $H-\gamma$ gives
\begin{equation}\label{eq:cov-EL}
 z^2 W^2=-3\operatorname{Cov}_\mu(U,H-\gamma)
          -\operatorname{Cov}_\mu(\gamma,H-\gamma).
\end{equation}
On $D_{1,R}=B_R\setminus K$ consider the vector field
\[
 Y=\tfrac12\nabla(\psi^2)-\frac{\psi^2}{u}\nabla u .
\]
It is $C^1$ up to the boundary even at critical points, since
$\psi^2=|\nabla u|^2/u$. On $\{g>0\}$, \eqref{eq:regular-density} gives
\[
 \diver Y=|\nabla\psi|^2+\psi\Delta\psi
             -\nabla(\psi^2/u)\cdot\nabla u
          =u^2|\nabla(\psi/u)|^2+\psi\Delta\psi\ge0 .
\]
The inequality holds everywhere by continuity, since the regular
set of the nonconstant harmonic function $u$ is dense.
On $\partial K$ the outer normal to $D_{1,R}$ is $n=-\nu$, so
\[
 \psi=\partial_n u=g,\qquad \partial_n\psi=g(H-\gamma),\qquad
 Y\cdot n=g^2(H-3\gamma).
\]
By \eqref{eq:farfield}, $Y=O(R^{-5})$ on $\partial B_R$. The
divergence theorem and \eqref{eq:chargeav} therefore give
\[
 \EE_\mu[\gamma(H-3\gamma)]
 =\frac{1}{8\pi^2 C}\int_{\partial K}g^2(H-3\gamma)\dd S
 =\lim_{R\to\infty}\frac{1}{8\pi^2 C}\int_{D_{1,R}}\diver Y\dd x\ge0 .
\]
Since $\EE_\mu(H-\gamma)=3\rho+2z$, we obtain
\begin{equation}\label{eq:cov-gamma}
 \operatorname{Cov}_\mu(\gamma,H-\gamma)
 \ge2\EE_\mu[\gamma^2]-z(3\rho+2z)
 =2\operatorname{Var}_\mu\gamma-3\rho z .
\end{equation}

Next, $U\in C^1(\R^4)$ is harmonic in $D_{1,R}$ and satisfies
$|U|+R|\nabla U|=O(R^{-2})$ on $\partial B_R$. Testing
\eqref{eq:weak-green} with $U$ and letting $R\to\infty$ yields
\begin{equation}\label{eq:testU}
 C\EE_\mu\big[U(H-\gamma)-\partial_n U\big]
 =\int_{U_\infty}U\dd\lambda\ge0 ,
\end{equation}
as the outer flux is $O(R^{-2})$ by \eqref{eq:farfield}.
Extend $n=-\nu$ to $\partial\Omega$. By $-\Delta U=8\chi_\Omega$
and mollification as in \eqref{eq:EL},
\[
 \av{\partial_n U}=\frac{8|\Omega|}{P(\Omega)}=\frac2\xi .
\]
To pass to the weighted average, put
$\ell_x(\theta)=\int_0^\infty\chi_\Omega(x+v\theta)\dd v$ and
$\dd\sigma=\dd S_\theta/(4\om)$ on $\mathbb S^3$. Rearrangement
on each ray gives
\[
 \ell_x(\theta)^4\le4\int_0^\infty v^3\chi_\Omega(x+v\theta)\dd v,
 \qquad \int_{\mathbb S^3}\ell_x^4\dd\sigma\le\frac{|\Omega|}{\om}=r .
\]
For every unit vector $e$, polar coordinates and H\"older's inequality
on the probability space $(\mathbb S^3,\sigma)$ give
\begin{align*}
 \partial_e U(x)
 =&\;8\int_{\mathbb S^3}(e\cdot\theta)\ell_x(\theta)\dd\sigma\\
 \le&\;8r^{1/4}\|(e\cdot\theta)_+\|_{L^{4/3}(\sigma)}
 \le8r^{1/4}\|(e\cdot\theta)_+\|_{L^2(\sigma)}
 =\sqrt8\,r^{1/4}.
\end{align*}
Thus $|\nabla U|\le3r^{1/4}$, and \eqref{eq:two-variances} gives
\[
 \EE_\mu\partial_n U
 =\frac2\xi+\frac{\av{(\gamma-\av\gamma)\partial_n U}}{\av\gamma}
 \ge\frac2\xi-3r^{1/4}\sqrt{zd/b}.
\]
Using $\EE_\mu U=1/b$ and $z/b-1/\xi=zd/(b\xi)$ in
\eqref{eq:cov-EL}, \eqref{eq:cov-gamma} and \eqref{eq:testU}, we get
\begin{align*}
 z^2W^2\le&\;3\left(\frac{3\rho+2z}b-\frac2\xi
             +3r^{1/4}\sqrt{zd/b}\right)+3\rho z,\\
 W^2\le&\;\left(\frac9{bz^2}+\frac3z\right)\rho
        +\frac{6d}{bz\xi}+\frac{9r^{1/4}\sqrt d}{\sqrt{bz^3}} .
\end{align*}
By \eqref{eq:transitionbounds} and \eqref{eq:smallparameters},
\[
 \rho<1/128,\qquad d=\eta_r\tau^2\le\tau/128,\qquad
 9r^{1/4}\sqrt d=9(r\eta_r^2)^{1/4}\tau
 \le\frac{9\tau}{(52\cdot128)^{1/4}}\le\tau .
\]
Since $\xi\ge b/z>9/10$, \eqref{eq:logs} now gives
\begin{align*}
 W^2\le&\;\frac{9(10/9)^3+3(10/9)}{128}
 +\left[\frac{6(10/9)^3}{128}+(10/9)^2\right]\tau\\
 =&\;\frac{635}{5184}+\frac{2525}{1944}\tau
 \le\frac2{15}(1+10\tau).\qedhere
\end{align*}
\end{proof}

\begin{prop}[Necessary condition for attainment]\label{prop:necessary}
If $R_0\Omega$ minimizes $\cE$ at mass $m>2m_0$, then with
$G=4+6h-3w$ and $W$ as in Lemma~\ref{lem:boundary-variance},
\begin{equation}\label{eq:lastnecessary}
 1\le\frac35 r\rho\,bz
 \left(\frac{14/5+45h}{2-2w+3h}\right)^2
 \left[G+\sqrt{G^2+5W^2/2}\right].
\end{equation}
\end{prop}
\begin{proof}
By \eqref{eq:diambound}, \eqref{eq:dimensionless} and
\eqref{eq:smallparameters}, $L=\operatorname{diam}\Omega$ satisfies
\begin{equation}\label{eq:Dr}
 L\le Cz(14/5+45h)\le\tfrac{13}4 Cz<4 C .
\end{equation}
We estimate the two boundary terms in \eqref{eq:exteriormoment}.

First, put $a_x=x\cdot\nu$. Integrate
\[
 \diver\left[(x\cdot\nabla u)\nabla u-\tfrac12 x|\nabla u|^2\right]
 =-|\nabla u|^2=-\diver(u\nabla u)
\]
over $B_R\setminus K$. The outward normal on the inner boundary is
$-\nu$, and both outer fluxes are $O(R^{-2})$.
Letting $R\to\infty$ gives
\[
 \tfrac12\int_{\partial K}a_xg^2\dd S
 =\int_{U_\infty}|\nabla u|^2\dd x
 =\int_{\partial K}g\dd S=4\pi^2 C .
\]
Together with the divergence theorem on $\Omega$ and centering, this yields
\[
 \xi\av{a_x}=1,\qquad \xi\av{a_x\gamma^2}=b,\qquad
 |a_x|\le |x|\le\frac1C\int|x-y|\dd\mu(y)\le L
 \quad(x\in\partial\Omega).
\]
Expanding $(\gamma-z)^2$ and applying \eqref{eq:two-variances},
\eqref{eq:Dr} and \eqref{eq:transitionbounds}, we obtain
\begin{align}
 \frac2r\int a_x\dd\mu
 =&\;2\xi\av{a_x\gamma}
 =z+\frac bz-\frac{\xi}{z}\av{a_x(\gamma-z)^2}
 \le z+\frac bz+Lzd \notag\\
 <&\;\frac{20}9+\frac4{52}\left(\frac{10}9\right)^2
 <\frac{12}5<2\sqrt2\left(\frac9{10}\right)^{3/2}
 <\frac{2C^{3/2}}r .\label{eq:normal-moment}
\end{align}

Next let $X,X'$ be independent with law $\mu/C$, and put
$M=\EE(X\otimes X)$. Then $\EE X=0$, $\tr M=S$ and
$\EE[(X\cdot X')^2]=\tr(M^2)\ge S^2/4$. Since $|X-X'|\le L$,
\begin{align*}
 2L^2S=L^2\EE|X-X'|^2
 \ge&\;\EE|X-X'|^4\\
 =&\;2\EE|X|^4+2S^2+4\tr(M^2)\\
 \ge&\;2\operatorname{Var}(|X|^2)+5S^2 .
\end{align*}
In particular, $0<S\le 2L^2/5$ since $\mu$ is not a point mass.
Using $\int(H-\gamma)\dd\mu=\mathcal A+\mathcal B$ and
Cauchy--Schwarz for the covariance gives
\[
 \int |x|^2(H-\gamma)\dd\mu
 \le S(\mathcal A+\mathcal B)+CzW\sqrt{S(L^2-5S/2)} .
\]
As $\mathcal A>0$, we can combine \eqref{eq:jensencharge},
\eqref{eq:exteriormoment} and \eqref{eq:normal-moment} to get
\begin{align*}
 \frac{CJ^2}{\mathcal A}
 \le&\;JS+\int_{U_\infty}|x|^2\dd\lambda\\
 \le&\;(J-\sqrt C)S+\int_{\partial K}|x|^2(H-\gamma)\dd\mu\\
 \le&\;Cz\left[G S+W\sqrt{S(L^2-5S/2)}\right],\\
 G=&\;\frac{J-\sqrt C+\mathcal A+\mathcal B}{Cz}
   =4+6h-3w .
\end{align*}
Writing $v=5S/L^2-1\in[-1,1]$, we find
\begin{align*}
 G S+W\sqrt{S(L^2-5S/2)}
 =&\;\frac{L^2}{5}\left(G+Gv+\sqrt{5/2}\,W\sqrt{1-v^2}\right)\\
 \le&\;\frac{L^2}{5}\left(G+\sqrt{G^2+5W^2/2}\right).
\end{align*}
Divide by $CJ^2/\mathcal A>0$ and use \eqref{eq:logs} and \eqref{eq:Dr}.
The factor multiplying the last parenthesis is at most
\[
 \frac{\mathcal A zL^2}{5J^2}
 =\frac{3\rho L^2}{5Cz(2-2w+3h)^2}
 \le\frac35r\rho\,bz
 \left(\frac{14/5+45h}{2-2w+3h}\right)^2 .
\]
This proves \eqref{eq:lastnecessary}.
\end{proof}

\section{Exclusion of all remaining masses}\label{sec:finish}

\begin{proof}[Conclusion of the proof of Theorem~\ref{thm:mass}\textup{(i), (ii)}]
Suppose $R_0\Omega$ attains $e(m)$ for $m>2m_0$. We show that
the right side of \eqref{eq:lastnecessary} is less than one.

For $0<w<5/6$ we have
\[
 \partial_h\frac{14/5+45h}{2-2w+3h}
 =\frac{45(2-2w)-42/5}{(2-2w+3h)^2}>0,\qquad
 \partial_h G=6 .
\]
Thus \eqref{eq:smallparameters} allows us to replace $h$ by $1/100$
in \eqref{eq:lastnecessary}. For fixed $W$ put
\[
 N(w)=2(1-w)+\tfrac3{100},\qquad G_0(w)=2N(w)+w,\qquad
 \Phi(w)=\frac{G_0(w)+\sqrt{G_0(w)^2+5W^2/2}}{N(w)^2}.
\]
Since $bz=e^{(4s+t)/3}$, \eqref{eq:lastnecessary} gives
\begin{equation}\label{eq:factored}
 1\le \tfrac35(\tfrac{13}4)^2
 \frac{\rho}{\eta_r}e^{(4s+t)/3}\,r\eta_r\Phi(w),\qquad
 w=e^{-s}/\sqrt r .
\end{equation}
By \eqref{eq:loss} and $\eta_r<1/128$,
\begin{equation}\label{eq:lossfraction}
 0<\frac{\rho}{\eta_r}\le1-\tau^2-\frac8{25\eta_r}(s^2+2t^2)
 \le1-\tau^2-40s^2-80t^2 .
\end{equation}

By Lemma~\ref{lem:separated-balls}, $j<r<j+1$ for an integer $j\ge2$.
The linear bounds in \eqref{eq:logf} give $r\eta_r\le\ell(r)$, where
\[
 \ell(R)=\frac1{128}\min\left\{\tfrac{11}2(R-j),
                \tfrac{22}5(j+1-R)\right\},\qquad j<R<j+1 .
\]
We locate the maximum of $\ell(R)\Phi(w_R)$ with $s,W$ fixed
and $w_R=e^{-s}/\sqrt R$. Since $e^{|s|}<(10/9)^{3/2}$, we have
$0<w_R<5/6$. For $w$ in this range,
\[
 0<\frac{\dd}{\dd w}\log\Phi(w)
 =\frac4{N(w)}-\frac3{\sqrt{G_0(w)^2+5W^2/2}}<\frac4{N(w)}
\]
by $G_0>2N$. Consequently
\[
 -5<-\frac{2w_R}{N(w_R)}
 <\frac{\dd}{\dd\log R}\log\Phi(w_R)<0 .
\]
The two branches of $\ell$ meet at $R_j=j+4/9$, and
\[
 \frac{\dd}{\dd\log R}\log\ell(R)=
 \begin{cases}
 R/(R-j)\ge 1+2/(4/9)=11/2,& j<R<R_j,\\
 -R/(j+1-R)<0,& R_j<R<j+1 .
 \end{cases}
\]
Thus $\ell(R)\Phi(w_R)$ is maximal at $R_j$. By
\eqref{eq:transitionbounds}, $w_{R_j}\le w_*:=(16/25)e^{-s}$, so
\begin{equation}\label{eq:mass-max}
 r\eta_r\Phi(w_r)
 \le\frac{22}{9\cdot128}\Phi(w_{R_j})
 <\frac1{52}\Phi(w_*),\qquad
 w_*<\tfrac{16}{25}(\tfrac{10}9)^{3/2}<\tfrac34 .
\end{equation}
Substituting \eqref{eq:lossfraction} and \eqref{eq:mass-max}
into \eqref{eq:factored} yields
\begin{equation}\label{eq:crossneed}
 1\le\frac3{5\cdot52}\left(\frac{13}4\right)^2
 (1-\tau^2-40s^2-80t^2)e^{(4s+t)/3}\Phi(w_*).
\end{equation}

For $|s|\le\tfrac32\log(10/9)$ we have $w_*<3/4$. Write
$N_*=N(w_*)>1/2$ and $G_*=G_0(w_*)>7/4$. By concavity of the
square root and \eqref{eq:varW},
\begin{equation}\label{eq:variance-factor}
 \frac{N_*^2\Phi(w_*)}{2G_*}
 \le1+\frac{5W^2}{8G_*^2}
 \le1+\frac1{35}(1+10\tau).
\end{equation}
Let $F(s)=\log(e^{4s/3}G_*/N_*^2)$. Since $w_*'=-w_*$,
\begin{align*}
 F'(s)=&\;\tfrac43+\frac{3w_*}{G_*}-\frac{4w_*}{N_*},\\
 F''(s)=&\;\frac{4w_*}{N_*}\left(1+\frac{2w_*}{N_*}\right)
  -\frac{3w_*}{G_*}\left(1+\frac{3w_*}{G_*}\right)<6(1+3)=24 .
\end{align*}
At $s=0$ we have $N_*=3/4$, $G_*=107/50$ and
$|F'(0)|=|4/3+96/107-256/75|<6/5$. Taylor's formula gives
\[
 \frac6{5\cdot52}\left(\frac{13}4\right)^2e^{F(s)}
 \le\frac{1391}{1500}\,e^{6|s|/5+12s^2}
 <\frac{13}{14}\,e^{6|s|/5+12s^2}.
\]
All factors in \eqref{eq:crossneed} are positive by
\eqref{eq:lossfraction}. Taking logarithms, using
\eqref{eq:variance-factor} and $\log(1+x)\le x$, we arrive at
\begin{align*}
 0\le&\;-\tfrac1{14}+\tfrac1{35}+\tfrac27\tau
       -\tau^2+\tfrac65|s|-28s^2+\tfrac13t-80t^2\\
 =&\;-\tfrac{6523}{705600}
   -\left(\tau-\tfrac17\right)^2
   -28\left(|s|-\tfrac3{140}\right)^2
   -80\left(t-\tfrac1{480}\right)^2<0 .
\end{align*}
This contradiction excludes minimizers for every $m>2m_0$.
\end{proof}

\begin{proof}[Proof of Theorem~\ref{thm:mass}\textup{(iii)}]
We first obtain equality in \eqref{eq:subadd} for a finite
decomposition of $m$. If $e(M)$ is not attained, the strict binding
criterion \cite[Theorem~3.1 and Remark~3.7]{FL} gives
\[
 e(s)+e(M-s)\le e(M)\qquad\text{for some }0<s\le M/2 .
\]
Starting with $m$, split any such $M$ into $s$ and $M-s$.
By part~\textup{(i)}, $\ms<M\le m$ at each split. Isoperimetry
and \eqref{eq:dilatione} yield
\begin{align*}
 4\om^{1/4}s^{3/4}
 \le&\;e(s)\le e(M)-e(M-s)\\
 \le&\;e(M)\left[1-\left(1-\frac{s}{M}\right)^{3/2}\right]
 \le\frac{3s}{2M}e(M)\le\frac{3s}{2\ms}e(m) .
\end{align*}
Each split increases the number $N$ of pieces by one, while
\[
 M-s\ge s\ge c_m:=\left(\frac{8\om^{1/4}\ms}{3e(m)}\right)^4,
 \qquad N\le m/c_m
\]
after every split. Thus the process terminates. By
parts~\textup{(i), (ii)}, all terminal masses $m_i$ are at most
$\ms$ and admit ball minimizers. Since the sum of the infima
never increases, \eqref{eq:subadd} gives
\begin{equation}\label{eq:finitesplit}
 \sum_i m_i=m,\qquad
 e(m)\le\sum_i e_{\rm ball}(m_i)=\sum_i e(m_i)\le e(m).
\end{equation}

For $M>0$, write $B(s)=e_{\rm ball}(s)+e_{\rm ball}(M-s)$
on $[0,M/2]$, setting $e_{\rm ball}(0)=0$. By \eqref{eq:ballenergy},
for $0<s<M/2$ we have
\begin{align*}
 B'(s)=&\;3\om^{1/4}\big[s^{-1/4}-(M-s)^{-1/4}\big]
              -\om^{1/2}\big[\sqrt{M-s}-\sqrt s\big]\\
 =&\;\big[\sqrt{M-s}-\sqrt s\big]
 \left[\frac{3\om^{1/4}}{[s(M-s)]^{1/4}
        (s^{1/4}+(M-s)^{1/4})}-\om^{1/2}\right].
\end{align*}
The last bracket decreases strictly from $+\infty$, since
\[
 (s(M-s))'=M-2s>0,\qquad
 (s^{1/4}+(M-s)^{1/4})'=\tfrac14(s^{-3/4}-(M-s)^{-3/4})>0 .
\]
Thus any interior critical point is a strict maximum, and
$B(s)>\min\{B(0),B(M/2)\}$ throughout $(0,M/2)$.
If $m_i<m_j$ in \eqref{eq:finitesplit}, set $M=m_i+m_j$.
Applying \eqref{eq:subadd} to the merged and the equalized pair gives
\[
 e(m)\le\sum_{k\ne i,j}e_{\rm ball}(m_k)+\min\{B(0),B(M/2)\}
 <\sum_{k\ne i,j}e_{\rm ball}(m_k)+B(m_i)=e(m).
\]
Hence all $m_i=m/N$, and \eqref{eq:subadd} yields
\[
 e(m)=N e_{\rm ball}(m/N)\le j e_{\rm ball}(m/j)
 \qquad\text{for every integer }j\ge1 .
\]
This proves \eqref{eq:energyall}.
\end{proof}

\section*{Acknowledgments}
The research of Chengxiang Zhang is supported by the National Natural Science
Foundation of China (Grant No. 12371107). The authors acknowledge the use of ChatGPT
(OpenAI) to assist with
selected calculations. They have independently verified all
mathematical arguments and calculations and take full responsibility
for the content of the paper.

\section*{Data availability}
No external datasets were used. All numerical estimates are derived in the text.

\renewcommand{\bibliofont}{\small}

\end{document}